\documentclass[11pt]{article}
\usepackage[utf8]{inputenc}
\usepackage[T1]{fontenc}
\usepackage{latexsym}
\usepackage{amsmath,amsthm,amssymb,mathrsfs}
\usepackage{wasysym,color}
\usepackage{graphicx}
\usepackage[title]{appendix}
\usepackage{comment,bm,amsfonts,relsize,float}
\usepackage{booktabs,enumitem}
\usepackage{etoolbox}
\apptocmd{\thebibliography}{\raggedright\setlength{\itemsep}{3pt}}{}{}
\usepackage[hidelinks]{hyperref}
\allowdisplaybreaks[4]
\setlist[enumerate]{label=(\roman*),leftmargin=2.4em,itemsep=2pt}
\numberwithin{equation}{section}
\theoremstyle{plain}

\newtheorem{theorem}{Theorem}[section]
\newtheorem{lemma}[theorem]{Lemma}
\newtheorem{proposition}[theorem]{Proposition}
\newtheorem{corollary}[theorem]{Corollary}
\theoremstyle{definition}
\newtheorem{definition}[theorem]{Definition}
\newtheorem{assumption}{Assumption}

\theoremstyle{remark}

\newcommand{\R}{\mathbb R}
\newcommand{\Z}{\mathbb Z}
\newcommand{\N}{\mathbb N}
\newcommand{\E}{\mathbb E}
\newcommand{\dd}{\mathrm d}
\newcommand{\Id}{\mathrm{Id}}
\newcommand{\X}{\mathbf X}
\newcommand{\HH}{\mathcal H}
\newcommand{\cA}{\mathcal A}
\newcommand{\cB}{\mathcal B}
\newcommand{\cD}{\mathfrak D}
\newcommand{\norm}[1]{\left\|#1\right\|}

\DeclareMathOperator{\dist}{dist}

\hypersetup{pdftitle={Pullback attractors and finite-lattice approximation for nonautonomous rough FitzHugh--Nagumo systems}}
\begin{document}
\title{%
\vspace*{-2cm}
  \Large\bfseries
  \shortstack[c]{%
    Random pullback attractors and spatial approximation\\
    for nonautonomous FitzHugh--Nagumo lattice systems\\
    driven by multiplicative rough noise%
    \thanks{This work was supported by the National Natural Science
    Foundation of China under grant~12371198 and funded by Natural Science Foundation of Jiangsu Province under grant~BK20260808.}%
  }%
}

\author{%
  Lijuan Zhang\textsuperscript{a},
  Xinjie Fang\textsuperscript{b},
  Jianhua Huang\textsuperscript{b}%
  \thanks{Corresponding author (\texttt{jhhuang32@nudt.edu.cn}).}\\[0.5em]
  \parbox{0.94\textwidth}{\centering\small\itshape
    \textsuperscript{a} School of Mathematics, Nanjing Audit University,
    Nanjing 211815, China\\
    \textsuperscript{b} College of Science, National University of Defense
    Technology, Changsha 410073, China
  }%
}
\date{}

\maketitle
\bigbreak\noindent{\bf Abstract.}
We study a nonautonomous FitzHugh--Nagumo system on an infinite
lattice with the classical cubic reaction and nonlinear multiplicative
forcing by a finite-dimensional geometric $p$-rough path, $2<p<3$.
Using a Lyapunov functional with an activation--recovery cross term
and a quartic potential, we obtain sixth-order dissipation estimates in local
Doss--Sussmann coordinates, uniformly in the truncation size, and
prove global pathwise well-posedness.
An ergodic bound on the rate of time subdivision yields an
exponential product estimate, which is then used to construct
a common tempered pullback absorbing ball.
Applying this estimate to the spatially
localized energy inequality, we obtain tail estimates uniform in
the truncation size and deduce pullback asymptotic compactness.
Consequently, the infinite lattice and its zero-boundary finite
truncations admit unique compact random pullback attractors in the
class of tempered families.
We also establish convergence of the finite-lattice attractors to
the infinite-lattice attractor in the one-sided Hausdorff semidistance.



\section{Introduction}

We consider the nonautonomous FitzHugh--Nagumo (FHN) system
on the infinite lattice $\Z$ given by
\begin{equation}\label{eq:model}
\begin{aligned}
 \dd u_i
 &= [u_{i+1}-2u_i+u_{i-1}+u_i(1-u_i)(u_i-a)-v_i+g_i(t)]\dd t
    +a_i\sum_{k=1}^m\zeta_{ik}(u_i)\dd\X_t^k,\\
 \dd v_i
 &= [\sigma u_i-\delta v_i+\ell_i(t)]\dd t,
 \qquad i\in\Z.
\end{aligned}
\end{equation}
Here $u_i$ and $v_i$ are the activation and recovery variables,
respectively. The parameter $0<a<1$ is the excitation threshold,
and $\sigma,\delta>0$ are the recovery feedback and decay parameters,
respectively. The functions $g_i$ and $\ell_i$ are nonautonomous
external forces.
The amplitudes $(a_i)_{i\in\Z}$ are square-summable, and the
coefficients $\zeta_{ik}(\cdot)$ are uniformly bounded.
We write the classical cubic reaction as
\[
 f(s)=s(1-s)(s-a)=-s^3+(1+a)s^2-as.
\]
The rough term in the activation equation is driven by a geometric
$p$-rough path $\X=(X,\mathbb X)$ over $\mathbb R^m$, with $2<p<3$.
In $\dd\X_t^k$, the index $k$ labels the driving coordinates, and
rough integration is defined with respect to the full lift $\X$.
The FHN model was developed to describe membrane
excitability~\cite{FitzHugh1961,Nagumo1962} and is widely used in
neural dynamics, cardiac electrophysiology, and the study of
excitable circuits~\cite{Cebrian2024}. Its lattice formulation
describes arrays of locally coupled excitable units. When such
an array is subject to time-dependent forcing and stochastic
perturbations with memory, its long-time response depends on
the history of the driving signals. Pullback attractors
characterize this response by fixing the observation time and
letting the initial time tend to $-\infty$.
In this paper, we study the existence of a compact random pullback attractor
for~\eqref{eq:model} and its approximation by the pullback
attractors of zero-boundary finite truncations.

The study of attractors for FHN lattice systems
has expanded from global attractors in the deterministic setting \cite{HuangLu2001, VW2005}
to long-time dynamics under various types of stochastic forcing. Huang~\cite{Huang2007}
combined an Ornstein--Uhlenbeck transformation with spatial tail
estimates to establish the existence of a random attractor for an
infinite FHN lattice driven by additive white noise.
For nonautonomous FHN lattices with multiplicative white noise,
Wang and Zhou~\cite{WangZhou2016} obtained random attractors in
weighted spaces and proved their upper semicontinuity as the
noise intensity tends to zero. Yang, Li, and
Caraballo~\cite{YangLiCaraballo2022} used uniform spatial tail
estimates to construct random pullback attractors for
nonautonomous delayed FHN lattices driven by nonlinear
Wong--Zakai noise and established upper semicontinuity as the
noise correlation time tends to infinity. Li and Xu~\cite{LiXu2022}
used spatial cutoffs to prove pullback asymptotic compactness in
weighted sequence spaces for FHN lattices with two random
coefficients and multiplicative noise. For FHN lattices driven by additive fractional Brownian motion
with Hurst parameter $H>1/2$, Gu and Li~\cite{GuLi2014} obtained
a singleton random attractor under suitable dissipativity
conditions.
Related results concern
weak pullback mean-square attractors and invariant measures in
weighted spaces~\cite{Chen2024}, as well as Wasserstein
convergence of invariant measures in the small-noise
limit~\cite{Li2026}.

Rough path theory provides a pathwise framework for constructing
random dynamical systems~\cite{BRS2017,FH2020}. Duc~\cite{Duc2022}
established random pullback attractors for dissipative rough
differential equations, and Duc and Jost~\cite{DJ2025} verified a
strong Lyapunov function criterion for a finite-dimensional FHN
model. For evolution equations with nonlinear multiplicative rough
noise, random pullback attractors have been constructed using
stopping-time estimates~\cite{YangLinZeng2023} and greedy time
partitions~\cite{BlessingNeamtuSeitz2025}.
Spatial approximation
of attractors has been studied for deterministic partly dissipative
lattices~\cite{Abdallah2005} and random Burgers--Huxley
lattices~\cite{SuWang2026}. Hong and Kloeden~\cite{HK2026} and
Zhang, Zhang, and Huang~\cite{ZZH2026} proved upper semicontinuity
under spatial truncation for lattices driven by H\"older noise and
nonlocal lattice delay equations driven by rough noise, respectively.
Both works assume uniformly bounded reaction derivatives. For the
classical cubic in~\eqref{eq:model}, whose derivative is unbounded,
we use the activation--recovery coupling in a Lyapunov functional
to obtain sixth-order dissipation with a remainder summable over
the infinite lattice. The resulting energy and spatial tail estimates
are uniform in the truncation size. Combining these estimates with
finite-time approximation on compact sets and pullback attraction,
we obtain the upper semicontinuity result~\eqref{eq:usc} for
zero-boundary truncations.

First, we retain the classical FHN cubic, whose derivative is unbounded, under nonlinear multiplicative rough noise. The recovery feedback in Assumption H1 controls the positive contribution of the cubic on \((a,1)\), where \(sf(s)>0\). Second, the activation–recovery cross term and the quartic potential in the Lyapunov functional~\eqref{eq:potential} cancel the mixed terms involving \(rf(s)\) in~\eqref{eq:reactioncancel}. Using~\eqref{eq:cubicshift}, we combine quadratic dissipation with
the term $-\xi f(s)^2$ to control $s^6$ and absorb the local
rough-flow perturbations uniformly in the truncation size. Since the flow displacements are square-summable, the restart multiplier \(1+\varepsilon_0\) can be chosen arbitrarily close to one while the remainder stays summable. An ergodic bound on the subdivision rate then gives the exponential product estimate~\eqref{eq:kernelestimate}, which yields a common tempered pullback absorbing ball. Third, applying
this estimate to the spatially localized energy inequality,
we obtain tail bounds that are uniform in the truncation size  (Proposition~\ref{prop:tails}).
Together with the common absorbing bound and invariance, these bounds imply relative compactness of the union of the zero-extended attractors (Theorem~\ref{thm:main}). Using the boundary residual estimate in Lemma \ref{lem:residual}, we establish finite-time convergence uniformly on compact sets, as stated in Theorem~\ref{thm:approx}. Combining this convergence with relative compactness and pullback attraction, we prove upper semicontinuity under zero-boundary spatial truncation \eqref{eq:usc}.

The paper is organized as follows. Section~\ref{sec:setting}
introduces the phase space, standing assumptions, and solution
framework. Section~\ref{sec:local} uses the Doss--Sussmann
transformation to derive uniform a priori estimates and prove
global pathwise well-posedness. Section~\ref{sec:longtime}
derives long-time energy estimates and constructs a common
tempered pullback absorbing ball for the infinite lattice and
its finite truncations. Section~\ref{sec:attractors} uses uniform
spatial tail estimates to prove pullback asymptotic compactness
and construct random pullback attractors. Section~\ref{sec:approx}
establishes finite-time convergence of the finite-lattice
solutions and upper semicontinuity of the pullback attractors
under spatial truncation.

\section{Preliminaries}\label{sec:setting}

Let \(\ell^2=\ell^2(\Z;\R)\) and let
\(\HH=\ell^2\times\ell^2\) be equipped with the weighted norm
\[ \norm{(u,v)}_{\HH}^2
 =\norm{u}_2^2+\sigma^{-1}\norm{v}_2^2,
 \qquad (u,v)\in\HH.
\]
Define the operators $A,B:\ell^2\to\ell^2$ by
\[
 (Au)_i=-u_{i+1}+2u_i-u_{i-1},\qquad
 (Bu)_i=u_{i+1}-u_i,\qquad i\in\Z,
\]
and set $\Delta=-A$. Then
$A=B^*B$ and
$\norm{\Delta}\le4$,
where $B^*$ denotes the adjoint of $B$.
For each nonnegative integer $N$, set
$\Lambda_N=\{-N,\ldots,N\}$.
Let $P_N$ denote the coordinate projection onto the subspace
of $\ell^2$ supported in $\Lambda_N$, and set $Q_N=I-P_N$.
We denote by $\iota_N$ the zero-extension operator.
Throughout, finite-lattice vectors are regarded as elements
of $\ell^2$ by setting their components outside $\Lambda_N$
equal to zero.
Applying $P_N$ componentwise on $\HH$, we define
$\HH_N:=P_N\HH$.
The discrete Laplacian with zero boundary conditions is
defined by $\Delta_N:=P_N\Delta\iota_N$.
For $N=0$, the truncation consists of the single lattice
site $i=0$. By zero extension, we have $u_{-1}=u_1=0$,
and hence $(\Delta_0u)_0=-2u_0$.

Throughout this paper, we impose the following assumptions
on the feedback parameters, noise coefficients, driving rough
path, and external forcing of system~\eqref{eq:model}.
\begin{assumption}\label{ass:reaction}
Set
\begin{equation}
 L_a:=\frac{(1-a)^2}{4},\qquad
 K_a:=\frac{a^2-a+1}{3},\qquad
 C_a:=\frac{2(1+a)^2}{9}-\frac a2.
 \nonumber
\end{equation}
Assume that there exists $\xi\in(L_a,\delta)$ such that,
with $d:=\delta-\xi>0$,
\begin{equation}
 \sigma>
 \max\left\{
 \xi K_a+\frac{4\xi^2}{d},\,
 \frac{\xi^2\delta^2}{d(\xi-L_a)},\,
 2\xi^2+2\xi C_a
 \right\}.\nonumber
\end{equation}
Consequently,
\begin{equation}
\begin{aligned}
 D_0:=\sigma-\xi K_a-\frac{4\xi^2}{d}>0,~~
 D_1:=\sigma(\xi-L_a)-
 \frac{\xi^2\delta^2}{d}>0,~~
 D_2:=\frac{\sigma}{2}-\xi^2-\xi C_a>0.
\end{aligned}\nonumber
\end{equation}
\end{assumption}

\begin{assumption}\label{ass:noise}
Let $\mathbf a=(a_i)_{i\in\Z}$ satisfy
$a_i\ge0$ for all $i\in\Z$,
$a\in\ell^2$ and
$\norm{\mathbf a}_{\infty}\le1$.
For every $i\in\Z$ and $1\le k\le m$, assume that
$\zeta_{ik}\in C_b^4(\R)$ and
\[
 \sup_{i\in\Z,1\le k\le m}
 \max_{0\le j\le4}
 \norm{\zeta_{ik}^{(j)}}_{\infty}<\infty.
\]
Without loss of generality, we assume that
$\norm{\mathbf a}_\infty\le1$, since a common amplitude
factor can be absorbed into the coefficient functions
$\zeta_{ik}$.
\end{assumption}

\begin{assumption}\label{ass:path}
Let $(\Omega,\mathcal F,\mathbb P)$ be a probability space
equipped with a measure-preserving ergodic measurable flow
$(\vartheta_t)_{t\in\R}$.
Let $p\in(2,3)$, and let $\X=(X,\mathbb X)$ be a measurable
random variable taking values in the space of two-sided
geometric $p$-rough paths over $\R^m$, endowed with the
Borel $\sigma$-algebra generated by the local
$p$-variation topology.
Assume that the shift relation
\begin{equation}\label{eq:roughshift}
 \X_{s,t}(\vartheta_r\omega)
 =\X_{s+r,t+r}(\omega)
\end{equation}
holds for all $r\in\R$ and $s\le t$ on a common
$\vartheta$-invariant set of full $\mathbb P$-measure.
For $s\le t$, define the continuous control
\begin{equation}\label{eq:control}
 w_\omega(s,t)
 :=
 \norm{X(\omega)}_{p\text{-var};[s,t]}^p
 +
 \norm{\mathbb X(\omega)}_{(p/2)\text{-var};[s,t]}^{p/2},
\end{equation}
and assume that
$\E\bigl[w_\omega(0,2)\bigr]<\infty$.
\end{assumption}

\begin{assumption}\label{ass:forcing}
Let $g,\ell\in L^2_{\mathrm{loc}}(\R;\ell^2)$.  Define
\begin{equation}\label{eq:forcing}
 F(t):=1+\norm{g(t)}_2^2+\norm{\ell(t)}_2^2+
 \norm{\mathbf a}_2^2,
 \qquad F_n:=\int_n^{n+1}F(t)\dd t,~~n\in\Z.
\end{equation}
For every $\varepsilon>0$, assume that there exists a constant $C_\varepsilon>0$ such that
$F_n\le C_\varepsilon e^{\varepsilon|n|}$, $n\in\Z$.
\end{assumption}

For each $1\le k\le m$, define the noise vector field $G_k:\HH\to\HH$ of the infinite system by
\begin{equation}\label{eq:1-1}
 G_k(u,v)=\left(\bigl(a_i\zeta_{ik}(u_i)\bigr)_{i\in\Z},\,0\right),
 \qquad (u,v)\in\HH.
\end{equation}
The second component is the zero element of $\ell^2$, so the rough forcing acts directly on the activation component.
On the truncated phase space $\HH_N$, define the
corresponding vector fields $G_{k,N}:\HH_N\to\HH_N$ by
\begin{equation}\label{eq:1-2}
 G_{k,N}:=P_NG_k\iota_N,\qquad k=1,\ldots,m.
\end{equation}

A pathwise solution of \eqref{eq:model} is a continuous
$\HH$-valued path $Y=(u,v)$ satisfying the corresponding
integral equation and controlled by $X$.
Its Gubinelli derivative $Y'_t\in\mathcal L(\R^m,\HH)$
is given by
\[
 Y'_t h=\sum_{k=1}^m G_k(Y_t)h^k,
 \qquad h=(h^1,\ldots,h^m)\in\R^m.
\]
More precisely, on every compact time interval,
\[
 Y_{s,t}:=Y_t-Y_s
 =\sum_{k=1}^mG_k(Y_s)X^k_{s,t}+R_{s,t},
\]
where $Y'$ has finite $p$-variation and the remainder $R$
has finite $p/2$-variation.
Rough integrals are understood in the controlled-path sense
with respect to the geometric rough path $\X$,
and time integrals are understood as Bochner integrals.

Whenever global pathwise solutions exist uniquely, let
$U(t,s;\omega)x$ denote the solution at time $t\ge s$
with initial state $x$ at time $s$, driven by $\X(\omega)$.
It follows from the uniqueness of solutions that
\[
 U(s,s;\omega)=\Id,\qquad
 U(t,r;\omega)\circ U(r,s;\omega)=U(t,s;\omega),
 \qquad s\le r\le t.
\]
For elapsed time $t\ge0$ and initial time $\tau\in\R$,
define
\begin{equation}\label{eq:cocycledefinition}
 \varphi(t,\tau,\omega)x
 :=U(\tau+t,\tau;\vartheta_{-\tau}\omega)x.
\end{equation}
By \eqref{eq:roughshift}, it holds that
\[
 \X_{\tau+r_1,\tau+r_2}(\vartheta_{-\tau}\omega)
 =\X_{r_1,r_2}(\omega),
 \qquad 0\le r_1\le r_2.
\]
The process property of $U$, together with
$\vartheta_{-(\tau+s)}\vartheta_s=\vartheta_{-\tau}$,
implies that $\varphi(0,\tau,\omega)=\Id$ and
\begin{equation}\label{eq:cocycle}
 \varphi(t+s,\tau,\omega)
 =\varphi(t,\tau+s,\vartheta_s\omega)
   \circ\varphi(s,\tau,\omega),
 \qquad s,t\ge0.
\end{equation}
In particular, the pullback evolution satisfies
\begin{equation}\label{eq:pullbackidentity}
 \varphi(t,\tau-t,\vartheta_{-t}\omega)
 =U(\tau,\tau-t;\vartheta_{-\tau}\omega),
 \qquad t\ge0.
\end{equation}
As $t\to\infty$, the terminal time $\tau$ and the noise
sample $\vartheta_{-\tau}\omega$ remain fixed,
while the initial time $\tau-t$ tends to $-\infty$.

\begin{definition}\label{def:universe}
Let $\cD$ consist of families $D=\{D(\tau,\omega)\}$ of nonempty bounded sets such that, for every $\tau\in\R$, $\omega\in\Omega_0$, and $\varepsilon>0$,
\begin{equation}\label{eq:tempered}
 \lim_{|s|\to\infty}e^{-\varepsilon|s|}
 \sup_{x\in D(\tau+s,\vartheta_s\omega)}\norm x_{\HH}^2=0.
\end{equation}
Here $\Omega_0\subset\Omega$ is the common
$\vartheta$-invariant set of full $\mathbb P$-measure
constructed from the rough-path assumptions in
Lemma~\ref{lem:fullset}, independently of the initial
family $D$.
A family satisfying \eqref{eq:tempered} is called \emph{tempered}.
Pullback attraction is understood pathwise for each
$D\in\cD$.
A family $\{K(\tau,\omega)\}_{(\tau,
\omega)\in\R\times\Omega_0}$
of nonempty closed subsets of $\HH$ is called a jointly
measurable family of random closed sets if, for every
$x\in\HH$, the map
$(\tau,\omega)\mapsto
 \inf_{y\in K(\tau,\omega)}\norm{x-y}_{\HH}$
is measurable with respect to
$\mathcal B(\R)\otimes(\mathcal F|_{\Omega_0})$.
For nonempty subsets $D_1,D_2\subset\HH$, define the
one-sided Hausdorff semidistance by
\[
 \dist_{\HH}(D_1,D_2)
 :=
 \sup_{x\in D_1}\inf_{y\in D_2}\norm{x-y}_{\HH}.
\]
\end{definition}
The initial families $(D_N)_{N\ge0}$ of the truncated
systems are called uniformly tempered if
\eqref{eq:tempered} holds uniformly in $N$.

\section{Global well-posedness and uniform a priori estimates}\label{sec:local}

In this section, we establish global existence and uniqueness
of pathwise solutions to \eqref{eq:model} and its finite-lattice
truncations, together with a priori estimates uniform in $N$.

\subsection{Coordinatewise rough flows and the Doss--Sussmann transformation}
\begin{lemma}\label{lem:hilbertnoise}
Under Assumption~\ref{ass:noise}, the vector fields $G_k$
defined by \eqref{eq:1-1} belong to $C_b^4(\HH;\HH)$.
The corresponding truncated vector fields $G_{k,N}$ defined by \eqref{eq:1-2}
have $C_b^4$ norms bounded uniformly in $k$ and $N$.
\end{lemma}

\begin{proof}
By \eqref{eq:1-1}, it suffices to consider the first
component
$G_k^u(u):=(a_i\zeta_{ik}(u_i))_{i\in\Z}$.
In view of the uniform boundedness of $\zeta_{ik}$, we have
$\norm{G_k^u(u)}_2^2
=\sum_{i\in\Z}a_i^2|\zeta_{ik}(u_i)|^2
 \le c\norm{\mathbf a}_2^2$.
For $j=1,\ldots,4$, the $j$th Fr\'echet derivative
is given componentwise by
\begin{equation}\label{eq:Gderivative}
 \bigl(D^jG_k^u(u)[h_1,\ldots,h_j]\bigr)_i
 =a_i\zeta_{ik}^{(j)}(u_i)
  \prod_{\ell=1}^j h_{\ell,i},
 \qquad i\in\Z,
\end{equation}
where $u,h_1,\ldots,h_j\in\ell^2$ and
$h_{\ell,i}$ denotes the $i$th component of $h_\ell$. Using Assumption~\ref{ass:noise} and the inequality
$\norm{h}_\infty\le\norm{h}_2$, we obtain
\[
\begin{aligned}
 &\norm{D^jG_k^u(u)[h_1,\ldots,h_j]}_2^2
 \le c\norm{\mathbf a}_\infty^2
   \sum_{i\in\Z}\prod_{\ell=1}^j|
   h_{\ell,i}|^2\\
 &\le c\norm{\mathbf a}_\infty^2
   \norm{h_1}_2^2
   \prod_{\ell=2}^j\norm{h_\ell}_\infty^2
 \le c\norm{\mathbf a}_\infty^2
   \prod_{\ell=1}^j\norm{h_\ell}_2^2.
\end{aligned}
\]
Let $u^n\to u$ in $\ell^2$. For the fourth derivative,
\[
\begin{aligned}
 &\sup_{\norm{h_\ell}_2\le1, \ell=1,\ldots,4}
 \norm{
 \bigl[D^4G_k^u(u^n)-D^4G_k^u(u)\bigr]
 [h_1,h_2,h_3,h_4]
 }_2\le
 \sup_{i\in\Z}
 a_i\left|
 \zeta_{ik}^{(4)}(u_i^n)-\zeta_{ik}^{(4)}(u_i)
 \right|.
\end{aligned}
\]
Given $\varepsilon>0$, the uniform boundedness of the
fourth derivatives and the decay $a_i\to0$ allow us to
choose $i_0$ such that
\[
 \sup_{|i|>i_0}
 a_i\left|
 \zeta_{ik}^{(4)}(u_i^n)-\zeta_{ik}^{(4)}(u_i)
 \right|<\frac{\varepsilon}{2}
 \qquad\text{for all }n.
\]
For this fixed $i_0$, coordinatewise convergence and
continuity on the finite set $\{|i|\le i_0\}$ give
\[
 \max_{|i|\le i_0}
 a_i\left|
 \zeta_{ik}^{(4)}(u_i^n)-\zeta_{ik}^{(4)}(u_i)
 \right|<\frac{\varepsilon}{2}
\]
for all sufficiently large $n$.
Thus the fourth derivative is continuous.

For $j=1,2,3$, the mean value theorem and the uniform
boundedness of $\zeta_{ik}^{(j+1)}$ yield
\[
\begin{aligned}
 &\sup_{\norm{h_\ell}_2\le1,\ell=1,\ldots,j}
 \norm{
 \bigl[D^jG_k^u(u^n)-D^jG_k^u(u)\bigr]
 [h_1,\ldots,h_j]
 }_2\\
 &\quad\le
 \sup_{i\in\Z}
 a_i\left|
 \zeta_{ik}^{(j)}(u_i^n)-\zeta_{ik}^{(j)}(u_i)
 \right|\le
 c\norm{\mathbf a}_\infty\norm{u^n-u}_\infty\le
 c\norm{\mathbf a}_\infty\norm{u^n-u}_2
 \rightarrow0.
\end{aligned}
\]
Hence $G_k\in C_b^4(\HH;\HH)$.
Since coordinate projection and zero extension do not
increase norms, the same bounds hold for $G_{k,N}$,
uniformly in $k$ and $N$.
\end{proof}

\begin{lemma}\label{lem:flow}
Fix $0<\theta\le\tfrac12$. There exists a deterministic
constant $h_*>0$ such that, on any interval $[s,t]$ with
$w_\omega(s,t)\le h_*^p$, the pure-noise flow defined by
\begin{equation}\label{eq:pureflow}
 \dd\phi_i(r,z)
 =a_i\sum_{k=1}^m\zeta_{ik}(\phi_i(r,z))\,\dd\X_r^k,
 \qquad \phi_i(s,z)=z,
\end{equation}
satisfies, for all $r\in[s,t]$, $i\in\Z$, and $z\in\R$,
\begin{equation}\label{eq:smallflow}
 \phi_i(r,z)=z+\eta_i(r,z),\quad
 |\eta_i(r,z)|\le\theta a_i,\quad
 m_i(r,z):=(\partial_z\phi_i(r,z))^{-1},\quad |m_i(r,z)-1|\le\theta.
\end{equation}
For each $r\in[s,t]$, the map
\begin{equation}\label{eq:smallflow-0}
 \Phi_{s,r}(z,v)
 =\bigl((\phi_i(r,z_i))_{i\in\Z},\,v\bigr)
\end{equation}
is a $C^1$ bi-Lipschitz diffeomorphism of $\HH$.
Here $v$ denotes the second state component in \eqref{eq:model}.
The derivatives of $\Phi_{s,r}$ and $\Phi_{s,r}^{-1}$
are bounded and globally Lipschitz. The same bounds hold
for the corresponding maps on $\HH_N$, uniformly in $N$.
In particular, $m_i(r,\cdot)$ is globally Lipschitz with
a constant independent of $i$ and $r$.
\end{lemma}

\begin{proof}
Since $a_i\zeta_{ik}\in C_b^4(\R)$ for $k=1,\ldots,m$,
we apply \cite[Theorem~8.15 with $n=1$]{FH2020} after
reparametrizing time to conclude that the flow map
$z\mapsto\phi_i(r,z)$ is $C^2$ for each $r\in[s,t]$.
Its derivative $J_i(r,z):=\partial_z\phi_i(r,z)$
satisfies the tangent equation
\[
 \dd J_i(r,z)
 =a_i\sum_{k=1}^m
 \zeta_{ik}'(\phi_i(r,z))J_i(r,z)\,\dd\X_r^k,
 \qquad J_i(s,z)=1.
\]
Absorbing $a_i$ into the driver results in the rough path
$(a_iX,a_i^2\mathbb X)$ with control $a_i^p w_\omega$. For sufficiently small $w_\omega(s,t)$, the estimate in
\cite[\S1.1, (1.13)]{DJ2025} yields
\begin{equation}\label{eq:smallflow-1}
 |\phi_i(r,z)-z|\le c a_i w_\omega(s,t)^{1/p},
 \qquad
 |m_i(r,z)-1|\le c a_i w_\omega(s,t)^{1/p}
\end{equation}
for all $r\in[s,t]$ and $z\in\R$, with a constant $c$
independent of $i$, $r$, and $z$. We then choose $h_*>0$ sufficiently small to ensure that
the preceding estimates hold whenever
$w_\omega(s,t)\le h_*^p$ and that $ch_*\le\theta$.
Therefore both right-hand sides are bounded by $\theta a_i$,
which gives \eqref{eq:smallflow} since $a_i\le1$.

By \eqref{eq:smallflow}, $\partial_z\phi_i(r,z)>0$ for all
$z\in\R$ and $\phi_i(r,z)\to\pm\infty$ as $z\to\pm\infty$.
Thus $\phi_i(r,\cdot)$ is a bijection of $\R$ onto itself.
The $C^2$ regularity of $\phi_i(r,\cdot)$ and the inverse function theorem
then imply that it is a $C^2$ diffeomorphism.
Using \eqref{eq:smallflow} again and recalling that
$\theta\le\tfrac12$, we obtain
\[
 \frac23\le \frac{1}{1+\theta}
 \le J_i(r,z)=\frac{1}{m_i(r,z)}
 \le \frac{1}{1-\theta}\le2,
 \qquad r\in[s,t],\quad z\in\R.
\]
Fix $\kappa\in C_c^\infty(\R)$ with $\kappa=1$ on
$[1/2,5/2]$, and define
\[
 \widetilde V_{ik}(y,J)
 =a_i
 \begin{pmatrix}
  \zeta_{ik}(y)\\
  \zeta_{ik}'(y)\kappa(J)J
 \end{pmatrix}.
\]
Using $a_i\le1$ and the uniform $C_b^4$ bounds on
$\zeta_{ik}$, we have
\[
 \sup_{i,k}\norm{\widetilde V_{ik}}_{C_b^3(\R^2;\R^2)}
 \le c_\kappa\sup_{i,k}a_i\norm{\zeta_{ik}}_{C_b^4(\R)}
 <\infty,
\]
where $c_\kappa$ depends only on $\kappa$.
Since $\kappa(J_i(r,z))=1$ for $r\in[s,t]$, the flow and
tangent equations give
\[
\begin{aligned}
 \dd\begin{pmatrix}\phi_i(r,z)\\ J_i(r,z)\end{pmatrix}
 =\sum_{k=1}^m
   \widetilde V_{ik}\bigl(\phi_i(r,z),J_i(r,z)\bigr)
   \,\dd\X_r^k,~~~~
 \begin{pmatrix}\phi_i(s,z)\\ J_i(s,z)\end{pmatrix}
 =\begin{pmatrix}z\\1\end{pmatrix}.
\end{aligned}
\]
Furthermore, applying the initial-data stability estimate in
\cite[Theorem~8.5, \S8.6]{FH2020}
yields, for $z,\widetilde z\in\R$,
\begin{equation}\label{eq:Jlip}
 \sup_{r\in[s,t]}|J_i(r,z)-J_i(r,\widetilde z)|
 \le c|z-\widetilde z|,
\end{equation}
where $c$ is independent of $i$, $z$ and $\widetilde z$.
Since $\phi_i(r,\cdot)$ is $C^2$, \eqref{eq:Jlip} implies
that $|\partial_z^2\phi_i(r,z)|\le c$.
Using $m_i=J_i^{-1}$ and $J_i\ge2/3$, we obtain
$|\partial_z m_i(r,z)|\le c$.
It follows that
\[
\begin{aligned}
 \sup_{i\in\Z,\ r\in[s,t], x\in\R}
 \left|\bigl(\phi_i(r,\cdot)^{-1}
 \bigr)''(x)\right|
 =
 \sup_{i\in\Z,\ r\in[s,t], z\in\R}
 \frac{|\partial_z^2\phi_i(r,z)|}{J_i(r,z)^3}
 \le c.
\end{aligned}
\]
Fix $r\in[s,t]$ and let $\psi_i$ denote either
$\phi_i(r,\cdot)$ or its inverse. In both cases,
$\sum_{i\in\mathbb Z}|\psi_i(z_i)-z_i|^2
\le\theta^2\sum_{i\in\mathbb Z}a_i^2<\infty$.
Thus the two coordinate maps are well defined on $\HH$.
The uniform bounds on $\psi_i'$ and $\psi_i''$ imply
that $D\Phi_{s,r}$ and $D(\Phi_{s,r}^{-1})$ are bounded
and globally Lipschitz. Hence
$\Phi_{s,r}$ is a $C^1$ bi-Lipschitz diffeomorphism. The same estimates
hold on $\HH_N$, uniformly in $N$.

Finally, for $s\le r\le r'\le t$, thanks to the flow property of $\Phi$, the small-control estimate
on $[r,r']$ and the uniform bound on $D\Phi_{s,r}$, we estimate
\begin{equation}\label{eq:flowtime}
\begin{aligned}
 &\sup_{y\in\HH}
 \norm{D\Phi_{s,r'}(y)-D\Phi_{s,r}(y)
 }=
 \sup_{y\in\HH}
 \norm{\bigl[D\Phi_{r,r'}(\Phi_{s,r}(y))-I\bigr]
 D\Phi_{s,r}(y)}\\
 &\quad\le
 \left(\sup_{x\in\HH}
 \norm{D\Phi_{r,r'}(x)-I}\right)
 \left(\sup_{y\in\HH}
 \norm{D\Phi_{s,r}(y)}\right)\le cw(r,r')^{1/p}.
\end{aligned}
\end{equation}
Let $x\in\HH$. Using the identity
$\Phi_{s,r'}^{-1}=\Phi_{s,r}^{-1}
\circ\Phi_{r,r'}^{-1}$,
the Lipschitz bound on $\Phi_{s,r}^{-1}$, and \eqref{eq:smallflow-1}, we obtain
\begin{equation}\label{eq:flowtime-1}
 \norm{
 \Phi_{s,r'}^{-1}(x)
 -\Phi_{s,r}^{-1}(x)}_{\HH}
 \le c\norm{\Phi_{r,r'}^{-1}(x)-x}_{\HH}
 \le c\norm{\mathbf a}_2\,w(r,r')^{1/p}.
\end{equation}
In view of $D(\Phi_{s,r}^{-1})(x)
 =\bigl[D\Phi_{s,r}
 (\Phi_{s,r}^{-1}(x))\bigr]^{-1}$,
making use of the uniform bounds on the inverse derivatives yields
\[
\begin{aligned}
 &\norm{D(\Phi_{s,r'}^{-1})(x)
       -D(\Phi_{s,r}^{-1})(x)}
 \le c\norm{
 D\Phi_{s,r'}\bigl(\Phi_{s,r'}^{-1}(x)\bigr)
 -D\Phi_{s,r}\bigl(\Phi_{s,r}^{-1}(x)\bigr)
 }\\
 &\quad\le c\Bigl(w(r,r')^{1/p}
 +\norm{\Phi_{s,r'}^{-1}(x)-
 \Phi_{s,r}^{-1}(x)}_{\HH}\Bigr)
 \le cw(r,r')^{1/p},
\end{aligned}
\]
where the second inequality uses \eqref{eq:flowtime} and the
spatial Lipschitz bound on $D\Phi_{s,r'}$, the last
inequality follows from \eqref{eq:flowtime-1}. The bound is uniform in $x\in\HH$. This completes the proof.

\end{proof}

Let $[a,b]$ be a small-control interval as in
Lemma~\ref{lem:flow}. For $r\in [a,b]$, set
\begin{equation}\label{eq:transformed-0}
 (u(r),v(r))=\Phi_{a,r}(z(r),v(r)),
 \qquad
 u_i(r)=\phi_i(r,z_i(r))=z_i(r)
 +\eta_i(r,z_i(r)).
\end{equation}
For an absolutely continuous
path $z$, the geometric chain rule gives
\[
 \dd u_i(r)
 =a_i\sum_{k=1}^m\zeta_{ik}(u_i(r))\,\dd\X_r^k
  +[m_i(r,z_i(r))]^{-1}\dot z_i(r)\,\dd r.
\]
Matching the drift terms in \eqref{eq:model} or its
finite truncation yields the Carath\'eodory system
\begin{equation}\label{eq:transformed}
\begin{aligned}
 \dot z_i
 &=m_i\bigl[(\Delta_N z)_i+(\Delta_N\eta)_i
            +f(z_i+\eta_i)-v_i+g_i(r)\bigr],\\
 \dot v_i
 &=\sigma(z_i+\eta_i)-\delta v_i+\ell_i(r).
\end{aligned}
\end{equation}
For finite $N$, we solve \eqref{eq:transformed} on the
lattice $\Lambda_N=\{-N,\ldots,N\}$ and set
$(z_i,\eta_i,v_i,m_i)=(0,0,0,1)$ for
$i\notin\Lambda_N$.
We next establish a one-to-one correspondence between
absolutely continuous solutions of \eqref{eq:transformed}
and controlled-path solutions of \eqref{eq:model}.

\begin{lemma}\label{lem:equivalence}
Let $[a,b]$ satisfy the small-control condition of
Lemma~\ref{lem:flow}. On each subinterval of $[a,b]$,
the change of variables
\[
 W_r=\Phi_{a,r}(Y_r),
 \qquad
 Y_r=\Phi_{a,r}^{-1}(W_r)
\]
gives a one-to-one correspondence between absolutely
continuous solutions $Y=(z,v)$ of \eqref{eq:transformed}
and $\HH$-valued controlled-path solutions $W=(u,v)$
of \eqref{eq:model}.
In particular,
for finite $N$, the same correspondence holds between
solutions of \eqref{eq:transformed} on $\Lambda_N$
and solutions of the zero-boundary truncation of
\eqref{eq:model}.

\end{lemma}

\begin{proof}
Write the drift of \eqref{eq:model} and
its finite truncations as
\[
 H(r,W)=
 \begin{pmatrix}
  \Delta_N u+f(u)-v+g(r)\\
  \sigma u-\delta v+\ell(r)
 \end{pmatrix},
 \qquad f(u)=(f(u_i))_i.
\]
We set $\Delta_\infty=\Delta$ and, for finite $N$, use
the restrictions of $g$ and $\ell$ to $\Lambda_N$.
Fix an arbitrary compact subinterval $I=[r_0,r_1]\subset[a,b]$.

\textbf{Step~1.}
Let $Y=(z,v)$ be a local absolutely continuous solution
of \eqref{eq:transformed} and set $W_r=\Phi_{a,r}(Y_r)$.
We show that $W$ solves
\eqref{eq:model} on $I$ in the controlled-path sense.
It follows from
$[D\Phi_{a,r}(Y_r)]^{-1}
 =\bigl((m_i(r,z_i(r))\cdot)_i,\cdot\bigr)$ that \eqref{eq:transformed} can be written as
\[
 \dot Y_r
 =[D\Phi_{a,r}(Y_r)]^{-1}H(r,W_r)
 \qquad\text{for a.e. }r.
\]
We rewrite the pure-noise flow $\Phi$ in $\HH$ as
\begin{equation}\label{eq:flowexpansion}
 \Phi_{r,t}(y)=y+\sum_kG_k(y)X^k_{r,t}
   +\sum_{j,k}DG_k(y)G_j(y)\mathbb X^{j,k}_{r,t}
   +\mathfrak e_{r,t}(y),
 \quad \norm{\mathfrak e_{r,t}(y)}_{\HH}\le cw(r,t)^{3/p}.
\end{equation}
For $r_0\le r\le t\le r_1$, set $V(r,t)=\int_r^t\|\dot Y_\xi\|_{\HH}\dd\xi$. Taylor's formula and the Lipschitz bound
on $D\Phi_{a,t}$ give
\begin{equation}\label{eq:flowexpansion-1}
\norm{\Phi_{a,t}(Y_t)-\Phi_{a,t}(Y_r)
       -D\Phi_{a,t}(Y_r)(Y_t-Y_r)}_{\HH}
\le c\int_0^1
     \xi\norm{Y_t-Y_r}_{\HH}^2\,\dd\xi
 \le cV(r,t)^2.
\end{equation}
Since $Y_t-Y_r=\int_r^t\dot Y_\xi\,\dd\xi$ and
$D\Phi_{a,\xi}(Y_\xi)\dot Y_\xi=H(\xi,W_\xi)$ for
a.e. $\xi$, we have
\begin{equation}\label{eq:flowexpansion-2}
D\Phi_{a,t}(Y_r)(Y_t-Y_r)-\int_r^t H(\xi,W_\xi)\,\dd\xi
=\int_r^t
   \bigl[D\Phi_{a,t}(Y_r)-D\Phi_{a,\xi}(Y_\xi)\bigr]
   \dot Y_\xi\,\dd\xi.
\end{equation}
By \eqref{eq:flowtime} and the Lipschitz bound on
$D\Phi_{a,\xi}$ in the state variable,
\[
\begin{aligned}
 &\norm{D\Phi_{a,t}(Y_r)-D\Phi_{a,\xi}(Y_\xi)}
\le
 \norm{D\Phi_{a,t}(Y_r)-D\Phi_{a,\xi}(Y_r)}
 +\norm{D\Phi_{a,\xi}(Y_r)-D\Phi_{a,\xi}(Y_\xi)}\\
 &\quad\le cw(\xi,t)^{1/p}+c\norm{Y_r-Y_\xi}_{\HH}
 \le c\bigl(w(r,t)^{1/p}+V(r,t)\bigr).
\end{aligned}
\]
Inserting this into \eqref{eq:flowexpansion-2} therefore yields \begin{equation}\label{eq:flowexpansion-3}
\norm{D\Phi_{a,t}(Y_r)(Y_t-Y_r)
        -\int_r^t H(\xi,W_\xi)\,\dd\xi}_{\HH}
 \le c\bigl(w(r,t)^{1/p}+V(r,t)\bigr)V(r,t).
\end{equation}
By the flow property,
$\Phi_{r,t}(W_r)=\Phi_{a,t}(Y_r)$. Hence
$W_t-\Phi_{r,t}(W_r)=\Phi_{a,t}(Y_t)-\Phi_{a,t}(Y_r)$.
Combining \eqref{eq:flowexpansion-1} and
\eqref{eq:flowexpansion-3}, we obtain
\begin{align}\label{eq:flowexpansion-4}
 &\norm{W_t-\Phi_{r,t}(W_r)
       -\int_r^t H(\xi,W_\xi)\,\dd\xi}_{\HH}
       \nonumber\\
 &\le
 \norm{\Phi_{a,t}(Y_t)-\Phi_{a,t}(Y_r)
       -D\Phi_{a,t}(Y_r)(Y_t-Y_r)}_{\HH}+
 \norm{D\Phi_{a,t}(Y_r)(Y_t-Y_r)
       -\int_r^t H(\xi,W_\xi)\,\dd\xi}_{\HH}
       \nonumber\\
&\le c\bigl(w(r,t)^{1/p}V(r,t)+V(r,t)^2\bigr).
\end{align}
Applying \eqref{eq:flowexpansion} at $y=W_r$ and using \eqref{eq:flowexpansion-4}, we estimate
\begin{align}\label{eq:mixedremainder}
 &\left\|
W_t-W_r-\int_r^t H(\xi,W_\xi)\,\dd\xi
 -\sum_{k=1}^m G_k(W_r)X^k_{r,t}
 -\sum_{j,k=1}^m
 DG_k(W_r)[G_j(W_r)]\mathbb X^{j,k}_{r,t}
 \right\|_{\HH}\nonumber\\
 &\quad\le
 \norm{W_t-\Phi_{r,t}(W_r)-\int_r^t H(\xi,W_\xi)\,\dd\xi}_{\HH}
 +\norm{\mathfrak e_{r,t}(W_r)}_{\HH}
 \nonumber\\
 &\quad\le c\bigl(w(r,t)^{3/p}
            +w(r,t)^{1/p}V(r,t)+V(r,t)^2\bigr).
\end{align}
By the uniform bound on $D\Phi_{a,\xi}$ and the identity
$H(\xi,W_\xi)=D\Phi_{a,\xi}(Y_\xi)\dot Y_\xi$,
we have
\[
 \norm{\int_r^t H(\xi,W_\xi)\,\dd\xi}_{\HH}
 \le c\int_r^t\norm{\dot Y_\xi}_{\HH}\,\dd\xi
 =cV(r,t).
\]
Since $w$ and $V$ are bounded on subintervals of $I$,
we have $w^{3/p}\le Cw^{2/p}$, $w^{2/p}\le Cw^{1/p}$,
and $w^{1/p}V+V^2\le CV$.
Using the uniform bounds on $G_k$ and $DG_k$ and the
estimates $|X_{r,t}|\le w(r,t)^{1/p}$ and
$|\mathbb X_{r,t}|\le w(r,t)^{2/p}$, we obtain from
\eqref{eq:mixedremainder} that
\begin{align}
 \norm{W_{r,t}}_{\HH}
 &\le C\bigl(w(r,t)^{1/p}+V(r,t)\bigr),
 \label{eq:mixedremainder-1}\\
 \norm{W_{r,t}-\sum_kG_k(W_r)X^k_{r,t}}_{\HH}
 &\le C\bigl(w(r,t)^{2/p}+V(r,t)\bigr).
 \label{eq:mixedremainder-2}
\end{align}
By the superadditivity of $w$ and the additivity of $V$,
\eqref{eq:mixedremainder-1} and \eqref{eq:mixedremainder-2}
imply that $W$ has finite $p$-variation and that the remainder
$W_{r,t}-\sum_kG_k(W_r)X^k_{r,t}$ has finite $p/2$-variation.
Since each $G_k$ is Lipschitz, the path $r\mapsto G_k(W_r)$
also has finite $p$-variation. Hence $W$ is controlled by
$X$ with Gubinelli derivative $(G_k(W))_{k=1}^m$.

Let $\pi$ be a partition of $I=[r_0,r_1]$. According to \eqref{eq:mixedremainder}, the
superadditivity of $w$ and the additivity of $V$, we have
\[
\begin{aligned}
 &\left\|
W_{r_1}-W_{r_0}
 -\int_{r_0}^{r_1}H(\xi,W_\xi)\,\dd\xi
 -\sum_{[r,t]\in\pi}\Bigl[
   \sum_{k=1}^m G_k(W_r)X^k_{r,t}
   +\sum_{j,k=1}^m
   DG_k(W_r)[G_j(W_r)]\mathbb X^{j,k}_{r,t}
 \Bigr]
 \right\|_{\HH}\\
 &\quad\le c\sum_{[r,t]\in\pi}
 \bigl(w(r,t)^{3/p}+w(r,t)^{1/p}V(r,t)+V(r,t)^2\bigr)\\
 &\quad\le c
 w(r_0,r_1)\max_{[r,t]\in\pi} w(r,t)^{3/p-1}
 +cV(r_0,r_1)\max_{[r,t]\in\pi}
   \bigl(w(r,t)^{1/p}+V(r,t)\bigr)
 \rightarrow0,
\end{aligned}
\]
as the mesh tends to zero.
Since $W$ is controlled by $X$ with Gubinelli derivative
$(G_j(W))_{j=1}^m$, the integrand $G_k(W)$ is controlled
by $X$ with Gubinelli derivative
$(DG_k(W)[G_j(W)])_{j=1}^m$. Hence
\[
\begin{aligned}
 &\lim_{|\pi|\to0}
 \sum_{[r,t]\in\pi}\Bigl[
   \sum_{k=1}^m G_k(W_r)X^k_{r,t}
   +\sum_{j,k=1}^m DG_k(W_r)[G_j(W_r)]
      \mathbb X^{j,k}_{r,t}
 \Bigr]=\sum_{k=1}^m
 \int_{r_0}^{r_1}G_k(W_\xi)\,\dd\X_\xi^k,
\end{aligned}
\]
and thus
\[
 W_{r_1}-W_{r_0}
 =\int_{r_0}^{r_1}H(\xi,W_\xi)\,\dd\xi
  +\sum_{k=1}^m\int_{r_0}^{r_1}G_k(W_\xi)\,\dd\X_\xi^k.
\]
Since $I$ was arbitrary, $W$ satisfies the integral
form of \eqref{eq:model} on every subinterval
$[r_{0},r_{1}]\subset[a,b]$ on which $Y$ is defined.

\textbf{Step~2.}
We next prove local uniqueness of solutions to the
original rough equation \eqref{eq:model}.
Write the drift as
\[
 H(r,W)=f_0(W)+(g(r),\ell(r)),
 \qquad
 f_0(u,v):=
 \begin{pmatrix}
  \Delta_Nu+f(u)-v\\
  \sigma u-\delta v
 \end{pmatrix}.
\]
Set $\mathcal I_r:=\int_a^r(g(\xi),\ell(\xi))\,\dd\xi$ and
$J_r:=(r,\mathcal I_r)$. Since $g,\ell\in L^2_{\mathrm{loc}}$, the path
$J_r=(r,\mathcal I_r)$ is absolutely continuous and satisfies
\[
 \norm{J}_{1\text{-var};[s,t]}
 \le t-s+\int_s^t\norm{(g(\xi),\ell(\xi))}_{\HH}\,\dd\xi.
\]
For the joint signal $Z_r:=(X_r,J_r)$ with values in
$\R^m\oplus\R\oplus\HH$, we use the projective tensor norm
at the second level. Let $\mathbf Z=(Z,\mathbb Z)$ denote the joint lift of
$Z=(X,J)$, with $\mathbb Z$ given by
\[
\mathbb Z_{s,t}
:=
\begin{pmatrix}
\mathbb X_{s,t} & \mathbb Z^{XJ}_{s,t}\\
\mathbb Z^{JX}_{s,t} & \mathbb Z^{JJ}_{s,t}
\end{pmatrix}
\]
and $\mathbb Z^{XX}_{s,t}:=\mathbb X_{s,t}$,
\[
\begin{aligned}
 \mathbb Z^{XJ}_{s,t}
 :=\int_s^t X_{s,\xi}\otimes\dd J_\xi,
 ~~
 \mathbb Z^{JX}_{s,t}
 :=\int_s^t J_{s,\xi}\otimes\dd X_\xi,
 ~~
 \mathbb Z^{JJ}_{s,t}
 :=\int_s^t J_{s,\xi}\otimes\dd J_\xi.
\end{aligned}
\]
These Young integrals are well defined since $J$ has
bounded variation and $X$ has finite $p$-variation,
with $1+1/p>1$.
The Young estimate gives
\begin{align}\label{eq:mixedremainder-3-0}
 \norm{\mathbb Z^{XJ}_{s,t}}+\norm{\mathbb Z^{JX}_{s,t}}
 \le cw(s,t)^{1/p}\norm{J}_{1\text{-var};[s,t]},
 ~~~~
 \norm{\mathbb Z^{JJ}_{s,t}}
 \le c\norm{J}_{1\text{-var};[s,t]}^2.
\end{align}
Thus $w(s,t)+\norm{J}_{1\text{-var};[s,t]}^p$ controls
both the first-level increment $Z_{s,t}=(X_{s,t},J_{s,t})$
and the second-level increment $\mathbb Z_{s,t}$. Splitting the Young integrals at $u$ and using Chen's
relation for $\X$, we obtain
\[
 \mathbb Z_{s,t}
 =\mathbb Z_{s,u}+\mathbb Z_{u,t}
  +Z_{s,u}\otimes Z_{u,t},
 \qquad s\le u\le t.
\]
Approximating $\X$ by smooth lifts in the $p$-variation
rough path topology and $J$ by smooth paths in
$1$-variation, we deduce from the same Young estimates
that $\mathbf Z$ is a geometric $p$-rough path.

Define $\widetilde G(W)\in\mathcal L(\mathcal U,\HH)$ by
\[
 \widetilde G(W)(x,\tau,h)
 =\sum_{k=1}^mG_k(W)x^k+f_0(W)\tau+h,
 \qquad (x,\tau,h)\in\R^m\oplus\R\oplus\HH.
\]
Recalling that $\Delta_N$ is bounded and that $f$ acts
componentwise as a cubic polynomial, we conclude that
$f_0$ is $C^3$ with derivatives bounded on bounded sets.
Together with Lemma~\ref{lem:hilbertnoise}, this implies
that $\widetilde G:\HH\to\mathcal L(\mathcal U,\HH)$
is $C^3$ and that its first three derivatives are bounded
on bounded subsets of $\HH$.

Let $W$ be a controlled-path solution of
\eqref{eq:model}. By the definition of $\widetilde G$ and the identity
$Z_{s,t}=(X_{s,t},t-s,\mathcal I_{s,t})$, we have
\begin{align}\label{eq:mixedremainder-3}
 W_t-W_s-\widetilde G(W_s)Z_{s,t}
 =W_t-W_s-\sum_{k=1}^mG_k(W_s)X^k_{s,t}
 -f_0(W_s)(t-s)-\mathcal I_{s,t}.
\end{align}
Let $\pi$ range
over all partitions of $I$. Due to the fact that $W$ is
controlled by $X$ with Gubinelli derivative $(G_k(W))_{k=1}^m$, it holds that
\begin{align}\label{eq:mixedremainder-4}
 \sup_\pi \sum_{[s,t]\in\pi}
 \norm{W_t-W_s-\sum_{k=1}^m G_k(W_s)X^k_{s,t}}_{\HH}^{p/2}
 <\infty.
\end{align}
The boundedness of $f_0(W)$ on $I$ gives
\[
 \norm{f_0(W_s)(t-s)+\mathcal I_{s,t}}_{\HH}
 \le c\bigl(t-s+\norm{\mathcal I_{s,t}}_{\HH}\bigr)
 \le c\norm{J}_{1\text{-var};[s,t]},
\]
and thus
\begin{align}\label{eq:mixedremainder-5}
 \sup_\pi\sum_{[s,t]\in\pi}
 \norm{f_0(W_s)(t-s)+\mathcal I_{s,t}}_{\HH}^{p/2}
 \le c\sup_\pi\sum_{[s,t]\in\pi}
       \norm{J}_{1\text{-var};[s,t]}^{p/2}
 \le c\norm{J}_{1\text{-var};I}^{p/2}<\infty.
\end{align}
Moreover, the finite $p$-variation of $W$ and the local
Lipschitz bounds on $\widetilde G$ imply that
$\widetilde G(W)$ has finite $p$-variation. Combining
this with \eqref{eq:mixedremainder-3}--\eqref{eq:mixedremainder-5}
shows that $W$ is controlled by $Z$ with Gubinelli
derivative $\widetilde G(W)$.

In the compensated Riemann sum for $\int \widetilde G(W)\,\dd\mathbf Z$,
the contribution of the block $\mathbb Z^{XX}_{s,t}=\mathbb X_{s,t}$
on each partition interval $[s,t]$ is
\[
 \sum_{j,k=1}^m DG_k(W_s)[G_j(W_s)]\mathbb X^{j,k}_{s,t}.
\]
On a compact solution interval $I$, the coefficients of
$\mathbb Z^{XJ}_{s,t}$, $\mathbb Z^{JX}_{s,t}$, and
$\mathbb Z^{JJ}_{s,t}$ in the compensated Riemann sums
are uniformly bounded. For a
partition $\pi$ of $I$, by \eqref{eq:mixedremainder-3-0} we have
\[
\begin{aligned}
 &\sum_{[s,t]\in\pi}
 \bigl(\norm{\mathbb Z^{XJ}_{s,t}}
      +\norm{\mathbb Z^{JX}_{s,t}}
      +\norm{\mathbb Z^{JJ}_{s,t}}\bigr)
 \le
 C\max_{[s,t]\in\pi}
 \bigl(w(s,t)^{1/p}+\norm{J}_{1\text{-var};[s,t]}\bigr)
 \norm{J}_{1\text{-var};I}
 \rightarrow0
\end{aligned}
\]
as the mesh tends to zero. Hence the total contribution of these three blocks to the
compensated Riemann sums vanishes as the mesh tends to zero.
Then
\[
\begin{aligned}
 &\sum_{[s,t]\in\pi}
 \Bigl[
 \widetilde G(W_s)Z_{s,t}
 +D\widetilde G(W_s)[\widetilde G(W_s)]\,
   \mathbb Z_{s,t}
 \Bigr]\\
 &=\sum_{[s,t]\in\pi}
 \Bigl[
 \sum_{k=1}^m G_k(W_s)X^k_{s,t}
 +\sum_{j,k=1}^m
 DG_k(W_s)[G_j(W_s)]\mathbb X^{j,k}_{s,t}
 \Bigr]\\
 &\quad+\sum_{[s,t]\in\pi} f_0(W_s)(t-s)
 +\mathcal I_{r_0,r_1}+o(1)\\
 &\xrightarrow{|\pi|\to0}
 \sum_{k=1}^m\int_I G_k(W_\xi)\,\dd\X_\xi^k
 +\int_I f_0(W_\xi)\,\dd\xi+\mathcal I_{r_0,r_1},
\end{aligned}
\]
where $o(1)$ denotes the sum, over $[s,t]\in\pi$, of
the contributions from the blocks $\mathbb Z^{XJ}_{s,t}$,
$\mathbb Z^{JX}_{s,t}$, and $\mathbb Z^{JJ}_{s,t}$,
which tends to zero as $|\pi|\to0$.
The sum on the left converges to the rough integral against
$\mathbf Z$, and the limit on the right equals $W_{r_1}-W_{r_0}$
by the integral form of \eqref{eq:model}. Consequently,
\[
 \int_{r_0}^{r_1} \widetilde G(W_\xi)\,\dd\mathbf Z_\xi=W_{r_1}-W_{r_0}.
\]
Thus every controlled-path solution of \eqref{eq:model}
solves the extended equation
$\dd W=\widetilde G(W)\,\dd\mathbf Z$.

Let $W$ and $\widetilde W$ be controlled-path solutions of
\eqref{eq:model} on a compact interval $I$, with
$W_{r_0}=\widetilde W_{r_0}$.
For $U\in\{W,\widetilde W\}$, write
$R^{U,\mathrm{ext}}_{s,t}
:=U_t-U_s-\widetilde G(U_s)Z_{s,t}$.
Define a continuous control for the driver and both solutions by
\[
\begin{aligned}
 \omega_*(s,t)
 =w(s,t)+\norm{J}_{1\text{-var};[s,t]}^p
 +\sum_{U\in\{W,\widetilde W\}}
 \left(
 \norm{\widetilde G(U)}_{p\text{-var};[s,t]}^p
 +\norm{R^{U,\mathrm{ext}}}_{(p/2)\text{-var};[s,t]}^{p/2}
 \right).
\end{aligned}
\]
Define $\tau(q):=q-r_0+\omega_*(r_0,q)$ for $q\in I$.
Thanks to the superadditivity of $\omega_*$, it holds that
\[
 \tau(t)-\tau(s)\ge t-s+\omega_*(s,t),
 \qquad r_0\le s\le t\le r_1.
\]
Thus $\tau$ is continuous and strictly increasing on $I$.
Under the time change, the interval $[s,t]\subset I$
corresponds to $[\tau(s),\tau(t)]$. By the definition
of $\omega_*$ and the bound
$\omega_*(s,t)\le\tau(t)-\tau(s)$, for each
$U\in\{W,\widetilde W\}$,
\[
\begin{aligned}
 \norm{Z_{s,t}}
 +\norm{\widetilde G(U_t)-\widetilde G(U_s)}
 &\le c|\tau(t)-\tau(s)|^{1/p},\\
 \norm{\mathbb Z_{s,t}}
 +\norm{R^{U,\mathrm{ext}}_{s,t}}_{\HH}
 &\le c|\tau(t)-\tau(s)|^{2/p}.
\end{aligned}
\]
Fix $\beta_*\in(1/3,1/p)$. The preceding estimates and
the invariance of rough integration under increasing
time changes show that $W\circ\tau^{-1}$ and
$\widetilde W\circ\tau^{-1}$ are $\beta_*$-H\"older
controlled solutions of the same reparametrized rough
differential equation. They have the same initial state
and hence agree locally by \cite[Theorem~8.3]{FH2020}.
Returning to the original time variable and applying
local uniqueness at subsequent times of agreement gives
$W=\widetilde W$ on $I$. The same argument applies to
each finite truncation in $\HH_N$.

\textbf{Step~3.}
Finally, let $W$ be a controlled-path solution of
\eqref{eq:model} on a compact interval $I=[r_0,r_1]$.
We show that the path
$r\mapsto \Phi_{a,r}^{-1}(W_r)$
is an absolutely continuous solution of \eqref{eq:transformed}
on all of $I$.
By Lemma~\ref{lem:flow} and the bounds on $f_0$ and $Df_0$
on bounded sets, for every $R>0$ there exists $c_R>0$ such that
\begin{align}\label{eq:mixedremainder-6}
 \norm{[D\Phi_{a,r}(Y)]^{-1}H(r,\Phi_{a,r}(Y))}_{\HH}
 \le c_R\bigl(1+\norm{g(r)}_2+\norm{\ell(r)}_2\bigr)
\end{align}
and
\[
\begin{aligned}
 &\norm{[D\Phi_{a,r}(Y)]^{-1}H(r,\Phi_{a,r}(Y))
 -[D\Phi_{a,r}(\bar Y)]^{-1}H(r,\Phi_{a,r}(\bar Y))}_{\HH}\\
 &\qquad\le c_R\bigl(1+\norm{g(r)}_2+\norm{\ell(r)}_2\bigr)
 \norm{Y-\bar Y}_{\HH}
\end{aligned}
\]
for all $\norm{Y}_{\HH},\norm{\bar Y}_{\HH}\le R$ and almost
every $r\in I$. The factor
$c_R(1+\norm{g(r)}_2+\norm{\ell(r)}_2)$ belongs to $L^1(I)$
because $g,\ell\in L^2_{\mathrm{loc}}$. For each fixed $Y$, the continuity of $\Phi_{a,r}(Y)$
and $[D\Phi_{a,r}(Y)]^{-1}$ in $r$, together with the
strong measurability of $g$ and $\ell$, implies that the map
$r\mapsto [D\Phi_{a,r}(Y)]^{-1}H(r,\Phi_{a,r}(Y))$
is strongly measurable as an $\HH$-valued function.
Therefore, by the Carath\'eodory existence theorem,
\eqref{eq:transformed} admits a local absolutely
continuous solution $Y$ with initial condition
$Y_{r_0}=\Phi_{a,r_0}^{-1}(W_{r_0})$.
We next show that $Y_r=\Phi_{a,r}^{-1}(W_r)$ throughout
the local interval of existence of $Y$.
It follows from Step~1 that the path $r\mapsto\Phi_{a,r}(Y_r)$
is a controlled-path solution of \eqref{eq:model} with
$\Phi_{a,r_0}(Y_{r_0})=W_{r_0}$.
The uniqueness established in Step~2 therefore gives
$\Phi_{a,r}(Y_r)=W_r$ the common interval of definition.
Consequently,
$Y_r=\Phi_{a,r}^{-1}(W_r)$ on that interval.
Moreover, the boundedness of $Y$ and \eqref{eq:mixedremainder-6}
give an integrable bound for $\dot Y$. Applying
\cite[Theorem~2.7]{HollyOrewczyk2000}, we conclude that
$Y$ extends to all of $I$.

\end{proof}

\subsection{Lyapunov functional and deterministic dissipation}

To derive dissipation estimates for the transformed lattice system
\eqref{eq:transformed}, we define the
Lyapunov functional $\mathcal V(u,v):=\sum_{i\in\mathbb Z}V(u_i,v_i)$,
where
\begin{equation}\label{eq:potential}
 \mathcal P(s):=\int_0^s f(q)\,\dd q
 =-\frac{s^4}{4}+\frac{1+a}{3}s^3-\frac{a}{2}s^2,
 ~~~~
 V(s,r):=\frac{\sigma}{2}s^2+\frac12r^2-\xi sr-\xi\mathcal P(s).
\end{equation}

\begin{lemma}\label{lem:cubic}
Under Assumption~\ref{ass:reaction}, there exist constants $c_0,c_1,c_2>0$ such that
for every $(u,v)\in\HH$ and $(s,r)\in\mathbb R^2$,
\begin{align}
 c_0\left(\norm{(u,v)}_{\HH}^2+\sum_i u_i^4\right)
 &\le\mathcal V(u,v)
 \le c_1\left(\norm{(u,v)}_{\HH}^2+\sum_i u_i^4\right),\label{eq:coercivity}\\
 V(s,r)&\le c_2(s^2+s^6+r^2).\label{eq:VH}
\end{align}
These constants are uniform in the truncation dimension. Moreover, with $M_a=9(1+a)^4+6a^2$,
\begin{equation}\label{eq:cubicshift}
 sf(s)\le L_as^2,\qquad f'(s)\le K_a,\qquad
 s^6\le6f(s)^2+M_as^2.
\end{equation}
\end{lemma}
\begin{proof}
In view of $f(s)=-s^3+(1+a)s^2-as$ and Assumption~\ref{ass:reaction}, it is easy to see that $sf(s)\le L_as^2$ and $f'(s)\le K_a$. Since $s^3=-f(s)+(1+a)s^2-as$, we have
\begin{equation}\label{eq:cubicshift-1}
 s^6\le3f(s)^2+3(1+a)^2s^4+3a^2s^2.
\end{equation}
Inserting $s^4\le\varepsilon s^6+(4\varepsilon)^{-1}s^2$ with $\varepsilon=[6(1+a)^2]^{-1}$ into \eqref{eq:cubicshift-1} implies that $s^6\le6f(s)^2+M_as^2$.
Furthermore, substituting the expression for $\mathcal P(s)$ into the definition of $V$, we obtain
\begin{align*}
 V(s,r)
 &=\left(\frac{\sigma}{2}+\frac{\xi a}{2}\right)s^2
   +\frac12r^2+\frac{\xi}{4}s^4
   -\frac{\xi(1+a)}{3}s^3-\xi sr
 \ge D_2s^2+\frac14r^2+\frac{\xi}{8}s^4,
\end{align*}
where we have used Young's inequality in the form
\begin{equation}\label{eq:cubicshift-2}
 \frac{1+a}{3}|s|^3
 \le \frac18s^4+\frac{2(1+a)^2}{9}s^2,
 \qquad
 \xi|sr|\le \frac14r^2+\xi^2s^2.
\end{equation}
With $c_0=\min\{D_2,\sigma/4,\xi/8\}>0$, it follows that
$V(s,r)\ge c_0\bigl(s^2+\sigma^{-1}r^2+s^4\bigr)$.
Summing this estimate over the lattice yields
\begin{align}\label{eq:cubicshift-3}
\mathcal V(u,v)
=\sum_{i\in\mathbb Z}V(u_i,v_i)
\ge  c_0\left(\|(u,v)\|_{\mathbb H}^2+\sum_{i\in\mathbb Z}u_i^4\right).
\end{align}
For the upper bound, \eqref{eq:cubicshift-2} gives
\begin{align}
 V(s,r)
 &\le \left(\frac{\sigma}{2}+\frac{\xi a}{2}\right)s^2
   +\frac12r^2+\frac{\xi}{4}s^4
   +\frac{\xi(1+a)}{3}|s|^3+\xi|sr| \nonumber\\
 &\le c_1\bigl(s^2+\sigma^{-1}r^2+s^4\bigr),
 \label{eq:cubicshift-4}
\end{align}
where
$c_1=\max\{
 \frac{\sigma}{2}+\frac{\xi a}{2}
 +\frac{2\xi(1+a)^2}{9}+\xi^2,\,
 \frac{3\sigma}{4},\,\frac{3\xi}{8}
 \}$. Since $\ell^2\subset\ell^4$, summing \eqref{eq:cubicshift-4}
over the lattice gives the upper bound in \eqref{eq:coercivity}.

Finally, inserting $2s^4\le s^2+s^6$ into \eqref{eq:cubicshift-4}, we conclude that
\[
 V(s,r)\le c_1\left(\frac32s^2+\frac12s^6+\sigma^{-1}r^2\right)
 \le c_2(s^2+s^6+r^2)
\]
with $c_2=c_1\max\{3/2,\sigma^{-1}\}$. All constants are independent
of the truncation dimension.
\end{proof}

Choose $\chi\in C^1([0,\infty);[0,1])$ such that $\chi=0$ on $[0,1]$
and $\chi=1$ on $[2,\infty)$, with $\norm{\chi'}_\infty\le L_\chi$.
For $K\ge2$, set $\rho_i=\chi(|i|/K)$ and
$\bar\rho_i=(\rho_i+\rho_{i+1})/2$. Define
\begin{equation}\label{eq:localenergies}
 \mathcal E=\mathcal V(z,v),\qquad
 \mathcal E_K=\sum_i\rho_i V(z_i,v_i),\qquad
 \mathcal E_\rho^{\nabla}(z)
=\sum_{i\in\mathbb Z}\bar\rho_i(z_{i+1}-z_i)^2.
\end{equation}
For the global energy estimate, we take $\rho_i=1$
for all $i\in\mathbb Z$, so that $\sum_i\rho_i V(z_i,v_i)=\mathcal E$.

\begin{lemma}\label{lem:laplace}
Suppose that Assumption~\ref{ass:reaction} holds. For each $i\in\mathbb Z$,
set
\begin{align}
\label{eq:deterministicdissipation-0}
 P_i=\sigma z_i-\xi v_i-\xi f(z_i),
 \qquad Q_i=v_i-\xi z_i.
\end{align}
Then there exists a constant $c>0$, independent of $N$ and $K$, such that
\begin{align}
 &\sum_{i\in\mathbb Z}\rho_i
 \bigl\{P_i[(\Delta_N z)_i+f(z_i)-v_i]
        +Q_i[\sigma z_i-\delta v_i]\bigr\}\notag\\
 &\quad\le -D_0\mathcal E_\rho^{\nabla}(z)
       -D_1\sum_{i\in\mathbb Z}\rho_i z_i^2
       -\frac d2\sum_{i\in\mathbb Z}\rho_i v_i^2
       -\xi\sum_{i\in\mathbb Z}\rho_i f(z_i)^2
       +\frac{c}{K}\mathcal E.
 \label{eq:deterministicdissipation}
\end{align}
The estimate holds for both the full lattice and its finite truncations,
with $\Delta_\infty=\Delta$ in the full-lattice case. For $\rho\equiv1$,
the estimate holds with the term $(c/K)\mathcal E$ omitted.
\end{lemma}

\begin{proof}
Unless otherwise specified, all sums are over $\mathbb Z$.
For finite $N$, we identify $z$, $v$, and $\Delta_N z$ with their
zero extensions to $\mathbb Z$. Then $(\Delta_N z)_i=\Delta z_i$
for $i\in\Lambda_N$, while $P_i=Q_i=0$ for $i\notin\Lambda_N$
because $f(0)=0$. For the full lattice, we set $\Delta_\infty=\Delta$.
It is clear that
\begin{align}
\label{eq:deterministicdissipation-0-1}
 &\sum_i\rho_i\bigl\{
 P_i[(\Delta_N z)_i+f(z_i)-v_i]+Q_i[\sigma z_i-\delta v_i]
 \bigr\}\nonumber\\
 &\quad=
 \sum_i\rho_i\bigl\{
 P_i[f(z_i)-v_i]+Q_i[\sigma z_i-\delta v_i]
 \bigr\}\nonumber\\
 &\quad
 +\sigma\sum_i\rho_i z_i\Delta z_i
 -\xi\sum_i\rho_i f(z_i)\Delta z_i
 -\xi\sum_i\rho_i v_i\Delta z_i.
\end{align}
By \eqref{eq:deterministicdissipation-0}, \eqref{eq:cubicshift},
and Assumption~\ref{ass:reaction}, we have
\begin{align}\label{eq:reactioncancel}
 P_i[f(z_i)-v_i]+Q_i[\sigma z_i-\delta v_i]
 &=\sigma z_if(z_i)-\xi f(z_i)^2-\xi\sigma z_i^2
        +\xi\delta z_iv_i-dv_i^2
        \nonumber\\
  &\leq -D_1z_i^2-(3d/4)v_i^2-\xi f(z_i)^2,
\end{align}
where we have used
$\xi\delta|z_i v_i|\le(d/4)v_i^2+(\xi^2\delta^2/d)z_i^2$.
Discrete summation by parts and the discrete product rule give
\begin{equation}\label{eq:weightedibp}
\begin{aligned}
 \sum_i\rho_i z_i\Delta z_i
 &=-\sum_i(\rho_{i+1}z_{i+1}-\rho_i z_i)(z_{i+1}-z_i)\\
 &=-\sum_i\bar\rho_i(z_{i+1}-z_i)^2
   -\frac12\sum_i(\rho_{i+1}-\rho_i)(z_{i+1}^2-z_i^2)\\
 &=-\mathcal E_\rho^\nabla(z)
   +\frac12\sum_i\Delta\rho_i\,z_i^2.
\end{aligned}
\end{equation}
Using $f'\le K_a$, $|\rho_{i+1}-\rho_i|\le L_\chi/K$ and $|f(x)+f(y)|\,|y-x|
 \le c(x^2+y^2+x^4+y^4)$,
we obtain
\begin{equation}\label{eq:nonlinearibp}
 -\sum_i\rho_i f(z_i)\Delta z_i
 \le K_a\mathcal E_\rho^\nabla(z)
     +\frac{c}{K}\sum_i(z_i^2+z_i^4).
\end{equation}
Similarly,
\begin{equation}\label{eq:laplacenorm}
 \sum_i\rho_i|\Delta z_i|^2
\le 4\mathcal E_\rho^{\nabla}(z)
\le 16\sum_i\rho_i z_i^2+\frac{8L_\chi}{K}\norm{z}_2^2,
\end{equation}
which together with Young's inequality implies that
\begin{equation}\label{eq:laplaceperturb}
 -\xi\sum_i\rho_i v_i\Delta z_i
 \le\frac d4\sum_i\rho_i v_i^2+\frac{\xi^2}{d}\sum_i\rho_i|\Delta z_i|^2
 \le\frac d4\sum_i\rho_i v_i^2+\frac{4\xi^2}{d}\mathcal E_\rho^{\nabla}(z).
\end{equation}
Substituting \eqref{eq:reactioncancel}, \eqref{eq:weightedibp},
\eqref{eq:nonlinearibp}, and \eqref{eq:laplaceperturb} into
\eqref{eq:deterministicdissipation-0-1} yields
\begin{align*}
 &\sum_i\rho_i\bigl\{
 P_i[(\Delta_N z)_i+f(z_i)-v_i]+Q_i[\sigma z_i-\delta v_i]
 \bigr\}\\
 &\quad\le
 -\left(\sigma-\xi K_a-\frac{4\xi^2}{d}\right)
       \mathcal E_\rho^\nabla(z)
 -D_1\sum_i\rho_i z_i^2\\
 &\qquad
 -\left(\frac{3d}{4}-\frac d4\right)\sum_i\rho_i v_i^2
 -\xi\sum_i\rho_i f(z_i)^2
 +\frac{\sigma}{2}\sum_i\Delta\rho_i\,z_i^2
 +\frac{\xi c}{K}\sum_i(z_i^2+z_i^4)\\
 &\quad\le
 -D_0\mathcal E_\rho^\nabla(z)
 -D_1\sum_i\rho_i z_i^2
 -\frac d2\sum_i\rho_i v_i^2
 -\xi\sum_i\rho_i f(z_i)^2
 +\frac{\sigma L_\chi+\xi c}{c_0K}\mathcal E.
\end{align*}
Here we used the definition of $D_0$,
$|\Delta\rho_i|\le 2L_\chi/K$, and
$\sum_i(z_i^2+z_i^4)\le c_0^{-1}\mathcal E$ by
\eqref{eq:coercivity}. The resulting constant is independent of
$N$ and $K$. If $\rho\equiv1$, then $\Delta\rho_i=0$ for every $i$, so the
second term on the right-hand side of \eqref{eq:weightedibp}
vanishes. The second term on the right-hand side of
\eqref{eq:nonlinearibp} can also be omitted, since it bounds
the localization remainder
$\frac12\sum_i(\rho_{i+1}-\rho_i)
 [f(z_{i+1})+f(z_i)](z_{i+1}-z_i)$,
which is zero.
\end{proof}

\subsection{Local energy estimates and global well-posedness}
Define
\begin{equation}\label{eq:tailforcing}
 F_K(t)=\sum_{|i|>K-1}
 \bigl(|g_i(t)|^2+|\ell_i(t)|^2+a_i^2\bigr),
 \qquad F_{K,n}=\int_n^{n+1}F_K(t)\,\dd t.
\end{equation}
By \eqref{eq:forcing}, $0\le F_{K,n}\le F_n$. Since $F_K(t)\to0$
for almost every $t$ and $F_K(t)\le F(t)$, dominated convergence
gives $F_{K,n}\to0$ as $K\to\infty$ for each fixed $n\in\mathbb Z$.
Set
$d_*=\min\left\{\frac{D_1}{1+M_a},\,\frac{\xi}{6},\,\frac d2\right\}>0$.
By \eqref{eq:cubicshift}, $s^2+s^6\le (1+M_a)s^2+6f(s)^2$.
It follows that, for all
$(s,r)\in\mathbb R^2$,
\[
 d_*(s^2+s^6+r^2)
 \le D_1s^2+\xi f(s)^2+\frac d2r^2.
\]

\begin{proposition}\label{prop:energy}
Fix a sufficiently small $\theta\in(0,1/2]$, and let $h_*$ be the
corresponding threshold given by Lemma~\ref{lem:flow}.
On any interval $[s_0,t_0]$ satisfying $w(s_0,t_0)\le h_*^p$,
every solution of \eqref{eq:transformed} satisfies, for almost every
$t\in[s_0,t_0]$,
\begin{align}
 \mathcal E'+\lambda_0\mathcal E+\frac{d_*}{4}\sum_i z_i^6
 &\le c F(t),\label{eq:energyineq}\\
 \mathcal E_K'+\lambda_0\mathcal E_K
     +\frac{d_*}{4}\sum_i\rho_i z_i^6
 &\le \frac{c}{K}\mathcal E+c F_K(t).\label{eq:tailineq}
\end{align}
Here $\lambda_0=d_*/(4c_2)$, with $c_2$ as in \eqref{eq:VH}.
The energies $\mathcal E$ and $\mathcal E_K$ are defined in
\eqref{eq:localenergies}, and $F$ and $F_K$ are given by
\eqref{eq:forcing} and \eqref{eq:tailforcing}, respectively.
The constants are independent of $N$ and $K$.
\end{proposition}

\begin{proof}
We first consider the cutoff weights $\rho_i=\chi(|i|/K)$.
Since $0\le\rho_i\le1$ and $\ell^2\subset\ell^\infty$,
the polynomial energy $\mathcal E_K$ is a $C^1$ functional on
$\mathcal H$. Applying the chain rule along the absolutely
continuous trajectory $(z,v)$, from \eqref{eq:transformed} and \eqref{eq:localenergies}-\eqref{eq:deterministicdissipation-0}, we obtain, for almost every $t$,
\begin{align}\label{eq:tailineq-1}
 &\mathcal E_K'
=\sum_i\rho_i(P_i\dot z_i+Q_i\dot v_i)
\nonumber\\
 &=\sum_i\rho_i\bigl\{
 P_i[(\Delta_N z)_i+f(z_i)-v_i]
 +Q_i(\sigma z_i-\delta v_i)\bigr\}
+\sum_i\rho_iP_i(m_i-1)
       [(\Delta_N z)_i+f(z_i)-v_i]
       \nonumber\\
 &+\sum_i\rho_iP_i m_i
       [(\Delta_N\eta)_i+f(z_i+\eta_i)-f(z_i)]
+\sigma\sum_i\rho_iQ_i\eta_i
       +\sum_i\rho_i(P_i m_i g_i+Q_i\ell_i)\nonumber\\
 &=: I_1+I_2+I_3+I_4+I_5.
\end{align}
Throughout the proof, $c$ denotes a positive constant that may
vary from line to line and is independent of $\theta$, $N$, and $K$.

By Lemma~\ref{lem:laplace} and the definition of $d_*$,
\begin{equation}\label{eq:tailineq-2}
 I_1\le -d_*\sum_i\rho_i(z_i^2+z_i^6+v_i^2)
          +\frac{c}{K}\mathcal E.
\end{equation}
The definitions of $P_i$ and $Q_i$, together with the cubic
expression for $f$ and $2z_i^4\le z_i^2+z_i^6$, give
$P_i^2+Q_i^2+f(z_i)^2\le c(z_i^2+z_i^6+v_i^2)$.
Using $|m_i-1|\le\theta$, Young's inequality, and
\eqref{eq:laplacenorm}, we obtain
\begin{align}
 |I_2|
 &\le c\theta\sum_i\rho_i
       \bigl(P_i^2+|(\Delta_N z)_i|^2+f(z_i)^2+v_i^2\bigr)
       \le c\theta\sum_i\rho_i(z_i^2+z_i^6+v_i^2)
       +\frac{c\theta}{K}\mathcal E,
 \label{eq:tailineq-3}
\end{align}
where the last step uses $\norm{z}_2^2\le c_0^{-1}\mathcal E$
from \eqref{eq:coercivity}.

By \eqref{eq:smallflow}, $|\eta_i|\le\theta a_i\le1/2$ and
$|m_i|\le3/2$. Thanks to the mean value theorem and $a_i\le1$, we find that
\[
 |f(z_i+\eta_i)-f(z_i)|^2
 \le c|\eta_i|^2(1+z_i^4)
 \le c\theta^2(a_i^2+z_i^2+z_i^6).
\]
If $\rho_i>0$, then $|i|>K$, so $i-1$, $i$, and $i+1$ all lie
in $\{j:|j|>K-1\}$. The pointwise bound
\[
 |(\Delta_N\eta)_i|^2
 \le 4|\eta_{i-1}|^2+8|\eta_i|^2+4|\eta_{i+1}|^2
\]
therefore yields
\[
 \sum_i\rho_i|(\Delta_N\eta)_i|^2
 \le16\theta^2\sum_{|i|>K-1}a_i^2,
 \qquad
 \sum_i\rho_i|\eta_i|^2\le\theta^2\sum_{|i|>K-1}a_i^2.
\]
It follows from Young's inequality that
\begin{align}
 |I_{3}|+|I_{4}|&\le c\theta\sum_i\rho_i(P_i^2+Q_i^2)
   +\frac{c}{\theta}\sum_i\rho_i
       \bigl(|(\Delta_N\eta)_i|^2+
       |f(z_i+\eta_i)-f(z_i)|^2+
       |\eta_i|^2\bigr)\nonumber\\
 &\le c\theta\sum_i\rho_i(z_i^2+z_i^6+v_i^2)
       +c\theta\sum_{|i|>K-1}a_i^2,
       \label{eq:tailineq-4}\\
|I_{5}|&\le \frac{d_*}{4}\sum_i
\rho_i(z_i^2+z_i^6+v_i^2)
     +c\sum_i\rho_i
     (|g_i|^2+|\ell_i|^2).   \label{eq:tailineq-5}
\end{align}
Combining \eqref{eq:tailineq-1} with
\eqref{eq:tailineq-2}--\eqref{eq:tailineq-5}, and taking $C_*$
large enough to bound the combined coefficient of
$\theta\sum_i\rho_i(z_i^2+z_i^6+v_i^2)$, we obtain
\[
\begin{aligned}
 \mathcal E_K'
 &\le \left(-d_*+C_*\theta+\frac{d_*}{4}\right)
       \sum_i\rho_i(z_i^2+z_i^6+v_i^2)\\
 &\quad+\frac{c(1+\theta)}{K}\mathcal E
       +c\theta\sum_{|i|>K-1}a_i^2
       +c\sum_i\rho_i\bigl(|g_i(t)|^2+|\ell_i(t)|^2\bigr).
\end{aligned}
\]
Choose $\theta$ small enough that $C_*\theta\le d_*/4$. Then
$-d_*+C_*\theta+\frac{d_*}{4}\le-\frac{d_*}{2}$.
Since $\theta\le1/2$, $0\le\rho_i\le1$, and $\rho_i=0$ for
$|i|\le K$, we also have
\[
 \theta\sum_{|i|>K-1}a_i^2
 +\sum_i\rho_i\bigl(|g_i(t)|^2+|\ell_i(t)|^2\bigr)
 \le F_K(t).
\]
Substituting these bounds into the preceding estimate and using
$1+\theta\le3/2$, we obtain
\[
 \mathcal E_K'
 +\frac{d_*}{2}\sum_i\rho_i(z_i^2+z_i^6+v_i^2)
 \le \frac{c}{K}\mathcal E+cF_K(t).
\]
By \eqref{eq:VH},
$\mathcal E_K\le c_2\sum_i\rho_i(z_i^2+z_i^6+v_i^2)$.
With $\lambda_0=d_*/(4c_2)$, it follows that
\[
 \lambda_0\mathcal E_K+\frac{d_*}{4}\sum_i\rho_i z_i^6
 \le \frac{d_*}{2}\sum_i\rho_i(z_i^2+z_i^6+v_i^2).
\]
Combining the last two inequalities proves \eqref{eq:tailineq}.

For $\rho\equiv1$, we have $\sum_i\rho_i V(z_i,v_i)=\mathcal E$.
Since $\rho_{i+1}-\rho_i=\Delta\rho_i=0$ for every $i$,
Lemma~\ref{lem:laplace} applies with the term $(c/K)\mathcal E$
omitted. Repeating the argument used to derive \eqref{eq:tailineq}
then yields \eqref{eq:energyineq}.
\end{proof}

\begin{theorem}\label{prop:wellposed}
Suppose that Assumptions~\ref{ass:reaction} and \ref{ass:noise}
hold and that $g,\ell\in L^2_{\mathrm{loc}}(\R;\ell^2)$.
Let $p\in(2,3)$ and fix a geometric $p$-rough path
$\mathbf X=(X,\mathbb X)$ over $\R^m$, defined on $\R$ and of
finite $p$-variation on every compact time interval.
For every initial time $s\in\R$ and every initial state in $\HH$,
the infinite-lattice FitzHugh--Nagumo system~\eqref{eq:model} driven by
$\mathbf X$ admits a unique pathwise solution on $[s,\infty)$.
For every integer $N\ge0$, the same conclusion holds for the
zero-boundary truncation of \eqref{eq:model} to
$\Lambda_N=\{-N,\ldots,N\}$, with initial states in
$\HH_N=P_N\HH$ and discrete Laplacian $\Delta_N=P_N\Delta\iota_N$.
Moreover, for every $T>s$ and $R>0$, there is a constant $c>0$,
independent of $N$, such that any two solutions $Y$ and
$\widetilde Y$ of the same system driven by $\mathbf X$, with
$\|Y(s)\|_{\HH},\|\widetilde Y(s)\|_{\HH}\le R$, satisfy
\[
 \sup_{t\in[s,T]}\|Y(t)-\widetilde Y(t)\|_{\HH}
 \le c\|Y(s)-\widetilde Y(s)\|_{\HH}.
\]
For finite truncations, the $\HH$-norms are taken after zero extension.
\end{theorem}

\begin{proof}
Fix the driving rough path $\mathbf X$, an initial time $s$, and
$T>s$. Let $h_*$ be the threshold in Proposition~\ref{prop:energy}.
By continuity of $w$ and the identity $w(t,t)=0$, there is a
partition
$s=t_0<t_1<\cdots<t_M=T$ such that
$w(t_j,t_{j+1})\le h_*^p$ for
\(0\le j<M\).
The same partition applies to the full system \eqref{eq:model} and all its finite
truncations.

On each interval $[t_j,t_{j+1}]$, the transformed system
\eqref{eq:transformed} takes the form
\[
 \dot Y(t)
 =[D\Phi_{t_j,t}(Y(t))]^{-1}
 H\bigl(t,\Phi_{t_j,t}(Y(t))\bigr)
 \qquad\text{for a.e. }t.
\]
Since $f(r)=-r^3+(1+a)r^2-ar$, we have
for $\norm{u}_2,\norm{\widetilde u}_2\le R$,
\[
 \norm{f(u)-f(\widetilde u)}_2
 \le \bigl(3R^2+2(1+a)R+a\bigr)\norm{u-\widetilde u}_2.
\]
Combining this estimate with $\norm{\Delta_N}\le4$ and the uniform
flow bounds in Lemma~\ref{lem:flow}, we obtain
\begin{align}
 &\norm{[D\Phi_{t_j,t}(Y)]^{-1}
         H\bigl(t,\Phi_{t_j,t}(Y)\bigr)}_{\HH}
 \le c_R\bigl(1+\norm{g(t)}_2+\norm{\ell(t)}_2\bigr),
 \label{eq:driftenvelope}\\
 &\Bigl\|
 [D\Phi_{t_j,t}(Y)]^{-1}H\bigl(t,\Phi_{t_j,t}(Y)\bigr)
 -[D\Phi_{t_j,t}(\widetilde Y)]^{-1}
   H\bigl(t,\Phi_{t_j,t}(\widetilde Y)\bigr)
 \Bigr\|_{\HH}\notag\\
 &\qquad\le c_R\bigl(1+\norm{g(t)}_2\bigr)
               \norm{Y-\widetilde Y}_{\HH},
 \label{eq:driftlip}
\end{align}
for all $\norm{Y}_{\HH},\|\widetilde Y\|_{\HH}\le R$ and almost
every $t\in[t_j,t_{j+1}]$, with $c_R$ independent of $N$.

For each fixed $Y$, the maps $t\mapsto\Phi_{t_j,t}(Y)$ and
$t\mapsto[D\Phi_{t_j,t}(Y)]^{-1}$ are continuous. Taking strongly
Borel measurable representatives of $g$ and $\ell$, we conclude that
\[
 t\longmapsto [D\Phi_{t_j,t}(Y)]^{-1}
 H\bigl(t,\Phi_{t_j,t}(Y)\bigr)
\]
is strongly measurable. Since $g,\ell\in L^2_{\mathrm{loc}}(\R;\ell^2)$,
\eqref{eq:driftenvelope} and \eqref{eq:driftlip} provide, on each bounded
ball, a time-integrable majorant for the drift and a time-integrable
Lipschitz coefficient in the state variable. The Carath\'eodory theorem
for Banach-space ODEs \cite[Theorem~2.5]{HollyOrewczyk2000} therefore
gives a unique local absolutely continuous solution of
\eqref{eq:transformed} for each initial state.

Let $t_*\le t_{j+1}$ be the right endpoint of the maximal transformed
solution starting at $t_j$. By \eqref{eq:energyineq} and
\eqref{eq:coercivity}, for $t_j\le t<t_*$,
\begin{equation}\label{eq:driftlip-1}
 c_0\norm{Y(t)}_{\HH}^2
 \le \mathcal V(Y(t))
 \le \mathcal V(Y(t_j))+c\int_{t_j}^{t_{j+1}}F(r)\,\dd r.
\end{equation}
Thus $Y$ remains in a bounded ball. By \eqref{eq:driftenvelope}, for
$t_j\le r_1<r_2<t_*$,
\[
 \norm{Y(r_2)-Y(r_1)}_{\HH}
 \le c_R\int_{r_1}^{r_2}
       \bigl(1+\norm{g(r)}_2+\norm{\ell(r)}_2\bigr)\,\dd r.
\]
The right-hand side tends to zero as $r_1,r_2\uparrow t_*$.
Hence $Y(t)$ has a limit in $\HH$ at $t_*$. If $t_*<t_{j+1}$,
local existence at that limit extends the solution beyond $t_*$.
The solution therefore extends to $t_{j+1}$.
By Lemma~\ref{lem:equivalence}, $W(t)=\Phi_{t_j,t}(Y(t))$ is the unique
controlled-path solution of \eqref{eq:model} or its zero-boundary
finite-lattice truncation on $[t_j,t_{j+1}]$. Since
$\Phi_{t_j,t_j}=\mathrm{Id}$, we have $Y(t_j)=W(t_j)$.
Using \eqref{eq:smallflow}, \eqref{eq:coercivity},
\eqref{eq:driftlip-1}, and
$\sum_i u_i(t_j)^4\le \norm{W(t_j)}_{\HH}^4$, we obtain
\begin{align*}
 \sup_{t\in[t_j,t_{j+1}]}\norm{W(t)}_{\HH}
 &\le \theta\norm{\mathbf a}_2
       +\sup_{t\in[t_j,t_{j+1}]}\norm{Y(t)}_{\HH}\\
 &\le \theta\norm{\mathbf a}_2
       +c_0^{-1/2}
        \left[\mathcal V(Y(t_j))
              +c\int_{t_j}^{t_{j+1}}F(r)\,\dd r\right]^{1/2}\\
 &\le \theta\norm{\mathbf a}_2
       +c_0^{-1/2}
        \left[
        c_1\bigl(\norm{W(t_j)}_{\HH}^2+\norm{W(t_j)}_{\HH}^4\bigr)
        +c\int_{t_j}^{t_{j+1}}F(r)\,\dd r
        \right]^{1/2}.
\end{align*}
Iterating this estimate over the partition gives a bound on
$\sup_{t\in[s,T]}\norm{W(t)}_{\HH}$ that is uniform in $N$ for initial
data in a fixed bounded ball. Concatenation and local uniqueness
yield a unique solution on $[s,T]$. Since $T>s$ is arbitrary,
the solution is global.

Finally, let $W$ and $\widetilde W$ be two solutions of the same system
driven by $\mathbf X$, with initial states in a fixed bounded ball at
time $s$. On each $[t_j,t_{j+1}]$, write
$W(t)=\Phi_{t_j,t}(Y(t))$ and
$\widetilde W(t)=\Phi_{t_j,t}(\widetilde Y(t))$.
The preceding estimates place $Y$ and $\widetilde Y$ in a common
bounded ball, uniformly in $N$. From \eqref{eq:driftlip}, we obtain
\begin{align*}
 \norm{Y(t)-\widetilde Y(t)}_{\HH}
 &\le \norm{Y(t_j)-\widetilde Y(t_j)}_{\HH}+c_R\int_{t_j}^{t}
      \bigl(1+\norm{g(r)}_2\bigr)
      \norm{Y(r)-\widetilde Y(r)}_{\HH}\,\dd r.
\end{align*}
Using Gronwall's inequality results in
\[
 \norm{Y(t)-\widetilde Y(t)}_{\HH}
 \le \exp\left(
      c_R\int_{t_j}^{t}\bigl(1+\norm{g(r)}_2\bigr)\,\dd r
      \right)
      \norm{Y(t_j)-\widetilde Y(t_j)}_{\HH}.
\]
Since $\Phi_{t_j,t_j}=\mathrm{Id}$, the Lipschitz bound for
$\Phi_{t_j,t}$ now yields
\begin{align*}
 \sup_{t\in[t_j,t_{j+1}]}\norm{W(t)-\widetilde W(t)}_{\HH}
 &\le c_R\sup_{t\in[t_j,t_{j+1}]}
           \norm{Y(t)-\widetilde Y(t)}_{\HH}\\
 &\le c_R\exp\left(
       c_R\int_{t_j}^{t_{j+1}}\bigl(1+\norm{g(r)}_2\bigr)\,\dd r
       \right)
       \norm{W(t_j)-\widetilde W(t_j)}_{\HH}.
\end{align*}
Taking $c_R\ge1$ and iterating over the partition, we obtain
\[
 \sup_{t\in[s,T]}\norm{W(t)-\widetilde W(t)}_{\HH}
 \le c_R^M\exp\left(
       c_R\int_s^T\bigl(1+\norm{g(r)}_2\bigr)\,\dd r
       \right)
       \norm{W(s)-\widetilde W(s)}_{\HH},
\]
where both $M$ and $c_R$ are independent of $N$, which proves the asserted
Lipschitz estimate.
\end{proof}

\begin{theorem}\label{thm:cocycle}
Suppose that Assumptions~\ref{ass:reaction}, \ref{ass:noise},
and \ref{ass:path} hold and that
$g,\ell\in L^2_{\mathrm{loc}}(\R;\ell^2)$.
On the invariant set in \eqref{eq:roughshift}, the solution process
$(t,s,\omega,x)\mapsto U(t,s;\omega)x$ is jointly measurable and,
for each fixed $\omega$, is continuous in $(t,s,x)$ on $s\le t$.
The map $\varphi$ defined by \eqref{eq:cocycledefinition} is a
continuous nonautonomous random cocycle satisfying
\eqref{eq:cocycle}. The same assertions hold for the finite-lattice
solution processes and their associated cocycles.
\end{theorem}

\begin{proof}
Let $\mathbf Z$ and $\widetilde{\mathbf Z}$ be the joint lifts
of $\mathbf X=(X,\mathbb X)$ and
$\widetilde{\mathbf X}=(\widetilde X,\widetilde{\mathbb X})$
with the same path $J$, as in Lemma~\ref{lem:equivalence}.
Fix a compact interval $I$. For every subinterval $[u,v]\subset I$,
$Z_{u,v}-\widetilde Z_{u,v}
 =\bigl((X-\widetilde X)_{u,v},0\bigr)$,
and
\[
 \mathbb Z_{u,v}-\widetilde{\mathbb Z}_{u,v}
 =
 \begin{pmatrix}
  \mathbb X_{u,v}-\widetilde{\mathbb X}_{u,v}
  &
  \displaystyle\int_u^v (X-\widetilde X)_{u,r}\otimes\dd J_r
  \\[5pt]
  \displaystyle\int_u^v J_{u,r}\otimes\dd(X-\widetilde X)_r
  &
  0
 \end{pmatrix}.
\]
In view of $1/p+1>1$ and Young's inequality, we have
\begin{align*}
 &\left\|\int_u^v (X-\widetilde X)_{u,r}\otimes\dd J_r\right\|
 +\left\|\int_u^v J_{u,r}\otimes\dd(X-\widetilde X)_r\right\|
 \le c_p\norm{X-\widetilde X}_{p\text{-var};[u,v]}
              \norm{J}_{1\text{-var};[u,v]}.
\end{align*}
For any partition $\pi$ of $I$, using the Cauchy--Schwarz inequality yields
\begin{align*}
 &\left(\sum_{[u,v]\in\pi}
 \left[
 \norm{X-\widetilde X}_{p\text{-var};[u,v]}
 \norm{J}_{1\text{-var};[u,v]}
 \right]^{p/2}\right)^{2/p}\\
 &\quad\le
 \left(\sum_{[u,v]\in\pi}
       \norm{X-\widetilde X}_{p\text{-var};[u,v]}^p\right)^{1/p}
 \left(\sum_{[u,v]\in\pi}
       \norm{J}_{1\text{-var};[u,v]}^p
       \right)^{1/p}
 \le
 \norm{X-\widetilde X}_{p\text{-var};I}
 \norm{J}_{1\text{-var};I},
\end{align*}
where the last step uses superadditivity of the $p$-variation
raised to the power $p$ and the estimate
\[
 \left(\sum_{[u,v]\in\pi}\norm{J}_{1\text{-var};[u,v]}^p\right)^{1/p}
 \le \sum_{[u,v]\in\pi}\norm{J}_{1\text{-var};[u,v]}
 =\norm{J}_{1\text{-var};I}.
\]
Consequently,
\begin{align*}
 \norm{Z-\widetilde Z}_{p\text{-var};I}
 &=\norm{X-\widetilde X}_{p\text{-var};I},\\
 \norm{\mathbb Z-\widetilde{\mathbb Z}}_{(p/2)\text{-var};I}
 &\le c_p\Bigl(
      \norm{\mathbb X-\widetilde{\mathbb X}}_{(p/2)\text{-var};I}
      +\norm{X-\widetilde X}_{p\text{-var};I}
       \norm{J}_{1\text{-var};I}
      \Bigr).
\end{align*}
Since $J$ is fixed and has finite $1$-variation on every compact
interval $I$, these estimates imply that $\mathbf X\mapsto\mathbf Z$
is continuous in the local $p$-variation topology.

For $s\le t$, define the reparametrized rough path $\mathbf Z^{s,t}$
on $[0,1]$ by
\[
 \mathbf Z^{s,t}_{u,v}
 :=\mathbf Z_{s+u(t-s),\,s+v(t-s)},
 \qquad 0\le u\le v\le1.
\]
By approximation with smooth lifts, the map
$(s,t,\mathbf Z)\mapsto\mathbf Z^{s,t}$ is jointly continuous
with values in the $p$-variation rough path space on $[0,1]$.
Recall from Step~2 of the proof of Lemma~\ref{lem:equivalence}
that every controlled-path solution $W$ of \eqref{eq:model}
satisfies $\dd W=\widetilde G(W)\,\dd\mathbf Z$.
Let $\chi_R$ be a smooth radial cutoff equal to one for
$\norm{W}_{\HH}\le R$ and zero for $\norm{W}_{\HH}\ge 2R$.
Consider the cutoff equation on $[0,1]$
\begin{equation}\label{eq:driftlip-2}
 \dd W_R(r)
 =(\chi_R\widetilde G)(W_R(r))\,\dd\mathbf Z^{s,t}_r(\omega),
 \qquad W_R(0)=x.
\end{equation}
Since $\chi_R\widetilde G\in C_b^3$ and $2<p<3$, the universal
limit theorem \cite[Theorem~4.1]{Chevyrev2025} gives continuity
of the cutoff solution map with respect to the driving rough path
and the initial state, with values in $C([0,1];\HH)$ equipped with
the uniform norm. By Assumption~\ref{ass:path} and the continuity
of the maps above,
$(t,s,\omega,x)\mapsto(\mathbf Z^{s,t}(\omega),x)$ is jointly
measurable and, for each fixed $\omega$, continuous in $(t,s,x)$.
By composition, $(t,s,\omega,x)\mapsto W_R(\cdot;t,s,\omega,x)$
has both properties.

Fix $(t,s,\omega,x)$ with $s\le t$. By Theorem~\ref{prop:wellposed},
the trajectory $U(\cdot,s;\omega)x$ is bounded on $[s,t]$. For every
integer $n>\sup_{\iota\in[s,t]}\norm{U(\iota,s;\omega)x}_{\HH}$,
we have $\chi_n=1$ along this trajectory. Thus the path
$r\mapsto U(s+r(t-s),s;\omega)x$, $r\in[0,1]$,
solves the cutoff equation \eqref{eq:driftlip-2} with $R=n$
and initial value $x$.
By uniqueness, $W_n(1;t,s,\omega,x)=U(t,s;\omega)x$ for all
such $n$. Consequently,
\[
 U(t,s;\omega)x=\lim_{n\to\infty}W_n(1;t,s,\omega,x),
\]
so $(t,s,\omega,x)\mapsto U(t,s;\omega)x$ is jointly measurable
and, for each fixed $\omega$, continuous in $(t,s,x)$.

It follows from \eqref{eq:cocycledefinition} and the measurability
of the base flow that $\varphi$ is jointly measurable and continuous
in the state variable. Moreover,
$\varphi(0,\tau,\omega)
 =U(\tau,\tau;\vartheta_{-\tau}\omega)
 =\mathrm{Id}$.
For $t,r\ge 0$, the process property of $U$ and the group identity
$\vartheta_{-(\tau+r)}\circ\vartheta_r=\vartheta_{-\tau}$ give
\begin{align*}
 \varphi(t,\tau+r,\vartheta_r\omega)\circ\varphi(r,\tau,\omega)
 &=U(\tau+r+t,\tau+r;\vartheta_{-\tau}\omega)
   \circ U(\tau+r,\tau;\vartheta_{-\tau}\omega)\\
 &=U(\tau+r+t,\tau;\vartheta_{-\tau}\omega)
 =\varphi(t+r,\tau,\omega).
\end{align*}
The same argument applies to each finite-lattice truncation.
We complete the proof.
\end{proof}

\section{Long-time energy estimates and pullback absorption}\label{sec:longtime}
In this section, we derive long-time energy estimates that are
uniform in the truncation size and use them to construct a common
tempered pullback absorbing ball for the full lattice system
\eqref{eq:model} and its finite-dimensional truncations.

\subsection{Unit-time energy recurrences}
For each $n\in\mathbb Z$, set $t_0=n$ and construct a greedy
partition of $[n,n+1]$ by setting
\begin{equation}\label{eq:greedy-0}
 t_{j+1}
 =\inf\{r>t_j:w_\omega(t_j,r)\ge h_*^p\}\wedge(n+1),
 \qquad \inf\varnothing=+\infty,
\end{equation}
until $t_{j+1}=n+1$. By continuity,
$w_\omega(t_j,t_{j+1})\le h_*^p$ for every subinterval, with equality
whenever $t_{j+1}<n+1$. By superadditivity of the control $w_\omega$, the partition is
finite and satisfies
\begin{equation}\label{eq:greedy}
 1\le \#\{j:t_j<n+1\}\le 1+h_*^{-p}w_\omega(n,n+1).
\end{equation}
For each $s\in[n-1,n]$, using the inclusion $[n,n+1]\subset[s,s+2]$ and
\eqref{eq:roughshift}, we have
\begin{equation}\label{eq:Hcontrol}
 1+h_*^{-p}w_\omega(n,n+1)
 \le 1+h_*^{-p}w_\omega(s,s+2)
 =1+h_*^{-p}w_{\vartheta_s\omega}(0,2),
\end{equation}
which implies
\begin{equation}\label{eq:JZ}
 \#\{j:t_j<n+1\}
 \le \int_{n-1}^{n}
      \bigl(1+h_*^{-p}w_{\vartheta_s\omega}(0,2)\bigr)\,\dd s.
\end{equation}
The map $\omega\mapsto 1+h_*^{-p}w_\omega(0,2)$ is integrable
by Assumption~\ref{ass:path}.

\begin{lemma}\label{lem:fullset}
Under Assumption~\ref{ass:path}, there exists a $\vartheta$-invariant
set $\Omega_0$ of full measure such that, for every $\omega\in\Omega_0$,
\begin{align}
 \lim_{t\to\pm\infty}\frac{1}{t}
 \int_0^t w_{\vartheta_s\omega}(0,2)\,\dd s
 =\E[w_\omega(0,2)],~~
 \lim_{|n|\to\infty}\frac{1}{|n|}
 \int_{n-1}^{n}
 \bigl(1+h_*^{-p}w_{\vartheta_s\omega}(0,2)\bigr)\,\dd s=0.\nonumber
\end{align}
\end{lemma}

\begin{proof}
By Assumption~\ref{ass:path}, $w_\omega(0,2)$ is measurable and
$\E[w_\omega(0,2)]<\infty$. Since $(\vartheta_s)_{s\in\R}$ is
measure-preserving and ergodic, so is the reversed flow
$(\vartheta_{-s})_{s\in\R}$. Applying the continuous-time ergodic
theorem \cite[Corollary~10.9]{Kallenberg2002} to both flows yields
\[
 \lim_{T\to\infty}\frac1T\int_0^T
 w_{\vartheta_s\omega}(0,2)\,\dd s
 =
 \lim_{T\to\infty}\frac1T\int_0^T
 w_{\vartheta_{-s}\omega}(0,2)\,\dd s
 =\E[w_\omega(0,2)]
 \qquad\text{almost surely}.
\]
For $t=-T<0$, it holds that
\[
 \frac1t\int_0^t w_{\vartheta_s\omega}(0,2)\,\dd s
 =\frac1T\int_{-T}^0 w_{\vartheta_s\omega}(0,2)\,\dd s
 =\frac1T\int_0^T w_{\vartheta_{-s}\omega}(0,2)\,\dd s.
\]
Consequently,
\begin{equation}\label{eq:JZ-1}
 \lim_{t\to\pm\infty}\frac1t\int_0^t
 w_{\vartheta_s\omega}(0,2)\,\dd s
 =\E[w_\omega(0,2)]
 \qquad\text{almost surely}.
\end{equation}

Let $\Omega_0$ consist of the samples in the invariant set in
\eqref{eq:roughshift} for which \eqref{eq:JZ-1} holds. On that
invariant set, the integrand in  \eqref{eq:JZ-1} is locally bounded since
$w_{\vartheta_s\omega}(0,2)=w_\omega(s,s+2)$ and $w_\omega$ is
continuous. By nonnegativity of the integrand, the integral from
$0$ to $t$ is nondecreasing in $t$.
Consequently, for $T>1$,
\[
 \frac1T\int_0^{\lfloor T\rfloor}
 w_{\vartheta_{\pm s}\omega}(0,2)\,\dd s
 \le
 \frac1T\int_0^T w_{\vartheta_{\pm s}\omega}(0,2)\,\dd s
 \le
 \frac1T\int_0^{\lceil T\rceil}
 w_{\vartheta_{\pm s}\omega}(0,2)\,\dd s.
\]
Since $\lfloor T\rfloor/T$ and $\lceil T\rceil/T$ tend to one,
the two-sided limit is equivalent to
\[
 \lim_{n\to\infty}\frac1n\int_0^n
 w_{\vartheta_{\pm s}\omega}(0,2)\,\dd s
 =\E[w_\omega(0,2)].
\]
The map $(s,\omega)\mapsto
w_{\vartheta_{\pm s}\omega}(0,2)$ is jointly measurable because
the flow is jointly measurable and $\omega\mapsto w_\omega(0,2)$
is measurable. Integrating with respect to $s$ therefore shows
that, for each integer $n\ge 1$, the map
$\omega\mapsto \frac1n\int_0^n
 w_{\vartheta_{\pm s}\omega}(0,2)\,\dd s$
is measurable.
Thus $\Omega_0$ is measurable, and the
almost-sure convergence established in \eqref{eq:JZ-1} gives
$\mathbb P(\Omega_0)=1$.

To verify invariance, fix $\omega\in\Omega_0$ and $r\in\R$.
By the flow property, we have
\begin{align*}
 \frac1t\int_0^t w_{\vartheta_s(\vartheta_r\omega)}(0,2)\,\dd s
 &=\frac1t\int_r^{t+r} w_{\vartheta_s\omega}(0,2)\,\dd s\\
 &=\frac1t\int_0^{t+r} w_{\vartheta_s\omega}(0,2)\,\dd s
   -\frac1t\int_0^r w_{\vartheta_s\omega}(0,2)\,\dd s\\
 &\longrightarrow \E[w_\omega(0,2)]
 \qquad\text{as }t\to\pm\infty,
\end{align*}
which implies that $\vartheta_r\omega\in\Omega_0$.
As $r$ is arbitrary, $\Omega_0$ is $\vartheta$-invariant.

Finally, by \eqref{eq:JZ-1}, we obtain for $\omega\in\Omega_0$,
\[
 \int_0^t w_{\vartheta_s\omega}(0,2)\,\dd s
 =t\,\E[w_\omega(0,2)]+o(|t|)
 \qquad\text{as }t\to\pm\infty.
\]
Since $|n-1|/|n|\to1$ as $|n|\to\infty$, it follows that
\begin{align*}
 \int_{n-1}^n w_{\vartheta_s\omega}(0,2)\,\dd s
 &=\int_0^n w_{\vartheta_s\omega}(0,2)\,\dd s
   -\int_0^{n-1} w_{\vartheta_s\omega}(0,2)\,\dd s\\
 &=n\,\E[w_\omega(0,2)]
   -(n-1)\,\E[w_\omega(0,2)]+o(|n|)\\
 &=\E[w_\omega(0,2)]+o(|n|).
\end{align*}
Therefore,
\[
 \frac1{|n|}\int_{n-1}^n
 \bigl(1+h_*^{-p}w_{\vartheta_s\omega}(0,2)\bigr)\,\dd s
 =
 \frac{1+h_*^{-p}\E[w_\omega(0,2)]}{|n|}
 +o(1)
 \rightarrow 0
 \qquad\text{as }|n|\to\infty,
\]
which completes the proof.
\end{proof}

On a small-control interval $[a,b]$, let $(u,v)$ be a solution of
\eqref{eq:model} or its finite-dimensional truncation, and let $(z,v)$
be the corresponding solution of \eqref{eq:transformed}.
We write $u_i=z_i+\eta_i$ as in
\eqref{eq:transformed-0}.
By \eqref{eq:smallflow}, the definitions of $V$ and $\mathcal V$ given in \eqref{eq:potential} and Young' inequality, for any $\varepsilon_0>0$, we have
\begin{align}\label{eq:reset}
\mathcal V(u,v)-\mathcal V(z,v)
&\le \sum_i\bigl|V(z_i+\eta_i,v_i)-V(z_i,v_i)
\bigr|\nonumber\\
&\le \sum_i\Bigl[\varepsilon_0 V(z_i,v_i)
                +c_{\varepsilon_0}
(\eta_i^2+\eta_i^4)\Bigr]
\le \varepsilon_0\mathcal V(z,v)
  +c_{\varepsilon_0}
  \theta^2\norm{\mathbf a}_2^2,
\end{align}
where $c_{\varepsilon_0}$ depends only on the fixed parameters $(a,\sigma,\xi)$ and $\varepsilon_0$, and is independent of $N,K$.

Recall the cutoff weights $\rho_i=\chi(|i|/K)$ introduced before
\eqref{eq:localenergies}.
Proceeding as in the derivation of \eqref{eq:reset}, we obtain
\begin{align}\label{eq:reset-1}
\sum_i\rho_i V(u_i,v_i)
&\le (1+\varepsilon_0)\sum_i\rho_i V(z_i,v_i)
  +c_{\varepsilon_0}\theta^2\sum_i\rho_i a_i^2\nonumber\\
  &\le (1+\varepsilon_0)\sum_i\rho_i V(z_i,v_i)
  +c_{\varepsilon_0}\theta^2  \sum_{|i|>K-1}a_i^2
\end{align}
Fix $\theta$ as in Proposition~3.6 and take the corresponding
threshold $h_*$ from Lemma~3.2. With the dissipation rate $\lambda_0$
from Proposition~3.6, choose $\varepsilon_0>0$ sufficiently small that
\begin{equation}\label{eq:Mchoice}
 \bigl(1+h_*^{-p}\E[w_\omega(0,2)]\bigr)
 \log(1+\varepsilon_0)<\frac{\lambda_0}{2}.
\end{equation}

\begin{lemma}\label{lem:unit}
Let $\Omega_0$ be the invariant set of full measure from
Lemma~\ref{lem:fullset}, and let $F_n$ and $F_{K,n}$ be given by
\eqref{eq:forcing} and \eqref{eq:tailforcing}, respectively.
Fix $\omega\in\Omega_0$, $n\in\mathbb Z$, and $K\ge2$.
For $N\in\N_0$, let $(u^N,v^N)$ be a pathwise solution of the
zero-boundary truncation of \eqref{eq:model} on $\Lambda_N$.
For $N=\infty$, let $(u^\infty,v^\infty)$ be a pathwise solution
of \eqref{eq:model}. All solutions are driven by the rough path
associated with $\omega$.
There exists a deterministic constant $c_{\varepsilon_0}\ge1$,
uniform in $N$, $K$, $n$, and $\omega$, such that the following
estimates hold:
\begin{align}
\mathcal V(u^N(n+1),v^N(n+1))
&\le L_{1,n}
 \mathcal V(u^N(n),v^N(n))+L_{2,n}F_n,
 \label{eq:energyrecurrence}
\\[1ex]
\sum_i\rho_i V(u_i^N(n+1),v_i^N(n+1))
&\le L_{1,n}
 \sum_i\rho_i V(u_i^N(n),v_i^N(n))
 +L_{2,n}F_{K,n}\nonumber\\
&~~+\frac{L^{2}_{2,n}}{K}
 \bigl(\mathcal V(u^N(n),v^N(n))+F_n\bigr),
 \label{eq:tailrecurrence}
\end{align}
where $L_{1,n}:=e^{-\lambda_0}
 (1+\varepsilon_0)^{1+h_*^{-p}\int_{n-1}^n
 w_{\vartheta_s\omega}(0,2)\,\dd s}$ and
 $L_{2,n}:=c_{\varepsilon_0}
 (2+h_*^{-p}\int_{n-1}^n w_{\vartheta_s\omega}(0,2)\,\dd s)
 (1+\varepsilon_0)^{3+h_*^{-p}\int_{n-1}^n
 w_{\vartheta_s\omega}(0,2)\,\dd s}$.
Moreover, for $n\le \zeta_1\le \zeta_2\le n+1$,
\begin{align}
\mathcal V(u^N(\zeta_2),v^N(\zeta_2))
&\le L_{2,n}
 \bigl(\mathcal V(u^N(\zeta_1),v^N(\zeta_1))+F_n\bigr),
 \label{eq:partialenergy}
\\[1ex]
\sum_i\rho_i V(u_i^N(\zeta_2),v_i^N(\zeta_2))
&\le L_{2,n}
 \bigg(\sum_i\rho_i V(u_i^N(\zeta_1),v_i^N(\zeta_1))+F_{K,n}\bigg)
 \nonumber\\
&~~+\frac{L^{2}_{2,n}}{K}
 \bigl(\mathcal V(u^N(\zeta_1),v^N(\zeta_1))+F_n\bigr).
 \label{eq:partialtail}
\end{align}
\end{lemma}

\begin{proof}
Fix $n\le \zeta_1<\zeta_2\le n+1$. Restrict the greedy partition of $[n,n+1]$
defined in \eqref{eq:greedy-0} to $[\zeta_1,\zeta_2]$, and write the resulting
partition as $\zeta_1=t_0<\cdots<t_m=\zeta_2$. By \eqref{eq:JZ},
\begin{align}\label{eq:partialtail-1}
 m\le 1+h_*^{-p}\int_{n-1}^{n}w_{\vartheta_s\omega}(0,2)\,\dd s.
\end{align}
On $[t_j,t_{j+1}]$, the change of coordinates is based at $t_j$.
By the definition of the flow in \eqref{eq:smallflow-0} and the
initial condition $\phi_i(t_j,z_i)=z_i$, we have
$\Phi_{t_j,t_j}=I$. Hence $z^N(t_j)=u^N(t_j)$.
Integrating \eqref{eq:energyineq} with the integrating factor
$e^{\lambda_0(r-t_j)}$ gives
\begin{align*}
 \mathcal V(z^N(t_{j+1}),v^N(t_{j+1}))
 \le e^{-\lambda_0(t_{j+1}-t_j)}
       \mathcal V(u^N(t_j),v^N(t_j))
+c\int_{t_j}^{t_{j+1}}
       e^{-\lambda_0(t_{j+1}-r)}F(r)\,\dd r.
\end{align*}
Applying \eqref{eq:reset} at $t_{j+1}$, we obtain
\begin{align}\label{eq:partialtail-2}
 &\mathcal V(u^N(t_{j+1}),v^N(t_{j+1}))
\le (1+\varepsilon_0)\mathcal V(z^N(t_{j+1}),v^N(t_{j+1}))
       +c\theta^2\norm{\mathbf a}_2^2
       \nonumber\\
 &\le (1+\varepsilon_0)e^{-\lambda_0(t_{j+1}-t_j)}
       \mathcal V(u^N(t_j),v^N(t_j))
      +c\left(\int_{t_j}^{t_{j+1}}F(r)\,\dd r+\norm{\mathbf a}_2^2\right).
\end{align}
Iterating \eqref{eq:partialtail-2} over the partition and using
the definition of $F_n$ in \eqref{eq:forcing}, we obtain
\begin{align}\label{eq:partialtail-2-1}
\mathcal V(u^N(\zeta_2),v^N(\zeta_2))
&\le
\left[
 \prod_{j=0}^{m-1}
 \bigl((1+\varepsilon_0)e^{-\lambda_0(t_{j+1}-t_j)}\bigr)
\right]
\mathcal V(u^N(\zeta_1),v^N(\zeta_1))
\nonumber\\
&\quad+c\sum_{j=0}^{m-1}
\left[
 \prod_{k=j+1}^{m-1}
 \bigl((1+\varepsilon_0)e^{-\lambda_0(t_{k+1}-t_k)}\bigr)
\right]
\left(\int_{t_j}^{t_{j+1}}F(r)\,\dd r
      +\norm{\mathbf a}_2^2\right)
      \nonumber\\
&\le (1+\varepsilon_0)^m e^{-\lambda_0(\zeta_2-\zeta_1)}
       \mathcal V(u^N(\zeta_1),v^N(\zeta_1))
       \nonumber\\
&\quad+c(1+\varepsilon_0)^m
 \sum_{j=0}^{m-1}\left(\int_{t_j}^{t_{j+1}}F(r)\,\dd r+\norm{\mathbf a}_2^2\right)\\
&\le (1+\varepsilon_0)^m e^{-\lambda_0(\zeta_2-\zeta_1)}
       \mathcal V(u^N(\zeta_1),v^N(\zeta_1))
 +c(1+m)(1+\varepsilon_0)^m F_n.\nonumber
\end{align}
Taking $\zeta_1=n$ and $\zeta_2=n+1$ and using \eqref{eq:partialtail-1},
we obtain \eqref{eq:energyrecurrence}. For general $\zeta_1$ and $\zeta_2$,
the same bound on $m$, together with $e^{-\lambda_0(\zeta_2-\zeta_1)}\le 1$,
yields \eqref{eq:partialenergy}.

On each subinterval $[t_j,t_{j+1}]$, we have $z^N(t_j)=u^N(t_j)$.
Using \eqref{eq:reset-1} at $t_{j+1}$
and integrating \eqref{eq:tailineq} over $[t_j,t_{j+1}]$ with the
integrating factor $e^{\lambda_0(r-t_j)}$, we obtain
\begin{align}\label{eq:partialtail-3}
 &\sum_i\rho_i V(u_i^N(t_{j+1}),v_i^N(t_{j+1}))
 \nonumber\\
 &\le (1+\varepsilon_0)
  \sum_i\rho_i V(z_i^N(t_{j+1}),v_i^N(t_{j+1}))
  +c\sum_{|i|>K-1}a_i^2
  \nonumber\\
 &\le (1+\varepsilon_0)e^{-\lambda_0(t_{j+1}-t_j)}
 \sum_i\rho_iV(u_i^N(t_j),v_i^N(t_j))
 \nonumber\\
 &\quad+c\int_{t_j}^{t_{j+1}}
 e^{-\lambda_0(t_{j+1}-r)}
 \left(F_K(r)+\frac{1}{K}
 \mathcal V(z^N(r),v^N(r))\right)\,\dd r
 +c\sum_{|i|>K-1}a_i^2
 \nonumber\\
 &\le
 (1+\varepsilon_0)e^{-\lambda_0(t_{j+1}-t_j)}
 \sum_i\rho_i V(u_i^N(t_j),v_i^N(t_j))
 \nonumber\\
 &\quad+c\left(\int_{t_j}^{t_{j+1}}F_K(r)\,\dd r+\sum_{|i|>K-1}a_i^2\right)
 +\frac{c}{K}\int_{t_j}^{t_{j+1}}
 \mathcal V(z^N(r),v^N(r))\,\dd r,
\end{align}
where $c$ is independent of $N$, $K$, $n$, and $\omega$. Iterating \eqref{eq:partialtail-3} and using the bound
\[
 \prod_{k=j+1}^{m-1}
 \bigl((1+\varepsilon_0)e^{-\lambda_0(t_{k+1}-t_k)}\bigr)
 =(1+\varepsilon_0)^{m-j-1}e^{-\lambda_0(\zeta_2-t_{j+1})}
 \le (1+\varepsilon_0)^m,
\]
we deduce that
\begin{align}
 &\sum_i\rho_i V(u_i^N(\zeta_2),v_i^N(\zeta_2))
\le (1+\varepsilon_0)^m e^{-\lambda_0(\zeta_2-\zeta_1)}
       \sum_i\rho_i V(u_i^N(\zeta_1),v_i^N(\zeta_1))
\label{eq:partialtail-4}\\
 &+c(1+\varepsilon_0)^m
       \left(\int_{\zeta_1}^{\zeta_2}F_K(r)\,\dd r
       +m\sum_{|i|>K-1}a_i^2\right)
      +\frac{c(1+\varepsilon_0)^m}{K}
       \sum_{j=0}^{m-1}\int_{t_j}^{t_{j+1}}
                    \mathcal V(z^N(r),v^N(r))\,\dd r.\nonumber
\end{align}
Repeating the iteration leading to \eqref{eq:partialtail-2-1}
up to $t_j$ gives
\begin{align*}
 \mathcal V(u^N(t_j),v^N(t_j))
 &\le (1+\varepsilon_0)^j e^{-\lambda_0(t_j-\zeta_1)}
       \mathcal V(u^N(\zeta_1),v^N(\zeta_1))
 +c(1+\varepsilon_0)^j
       \left(\int_{\zeta_1}^{t_j}F(s)\,\dd s
        +j\norm{\mathbf a}_2^2\right),
\end{align*}
from which and \eqref{eq:energyineq}, it follows that for $r\in[t_j,t_{j+1}]$,
\begin{align*}
 \mathcal V(z^N(r),v^N(r))
 &\le e^{-\lambda_0(r-t_j)}
       \mathcal V(u^N(t_j),v^N(t_j))
       +c\int_{t_j}^{r}e^{-\lambda_0(r-s)}F(s)\,\dd s\\
 &\le (1+\varepsilon_0)^j e^{-\lambda_0(r-\zeta_1)}
       \mathcal V(u^N(\zeta_1),v^N(\zeta_1))\\
 &\quad+c e^{-\lambda_0(r-t_j)}(1+\varepsilon_0)^j
       \left(\int_{\zeta_1}^{t_j}F(s)\,\dd s
        +j\norm{\mathbf a}_2^2\right)
       +c\int_{t_j}^{r}e^{-\lambda_0(r-s)}F(s)\,\dd s\\
 &\le (1+\varepsilon_0)^j
       \mathcal V(u^N(\zeta_1),v^N(\zeta_1))
       +c(1+j)(1+\varepsilon_0)^jF_n\\
 &\le L_{2,n}
       \bigl(\mathcal V(u^N(\zeta_1),v^N(\zeta_1))+F_n\bigr).
\end{align*}
Consequently,
\begin{align}\label{eq:partialtail-5}
 &\sum_{j=0}^{m-1}\int_{t_j}^{t_{j+1}}
      \mathcal V(z^N(r),v^N(r))\,\dd r
\le \sum_{j=0}^{m-1}\int_{t_j}^{t_{j+1}}
      L_{2,n}\bigl(\mathcal V(u^N(\zeta_1),v^N(\zeta_1))+F_n\bigr)
      \,\dd r
      \nonumber\\
 &= L_{2,n}\bigl(\mathcal V(u^N(\zeta_1),v^N(\zeta_1))+F_n\bigr)
      (\zeta_2-\zeta_1)
 \le L_{2,n}\bigl(\mathcal V(u^N(\zeta_1),v^N(\zeta_1))+F_n\bigr).
\end{align}
From the definition of $F_{K,n}$ in \eqref{eq:tailforcing},
we observe that
\[
 \int_{\zeta_1}^{\zeta_2}F_K(r)\,\dd r
       +m\sum_{|i|>K-1}a_i^2
 \le (1+m)F_{K,n}.
\]
Inserting this and \eqref{eq:partialtail-5} into \eqref{eq:partialtail-4} yields \begin{align*}
 \sum_i\rho_i V(u_i^N(\zeta_2),v_i^N(\zeta_2))
 &\le L_{2,n}
       \bigg(\sum_i\rho_i V(u_i^N(\zeta_1),v_i^N(\zeta_1))
                   +F_{K,n}\bigg)\\
 &\quad+\frac{L_{2,n}^2}{K}
       \bigl(\mathcal V(u^N(\zeta_1),v^N(\zeta_1))+F_n\bigr),
\end{align*}
which proves \eqref{eq:partialtail}.
For $\zeta_1=n$ and
$\zeta_2=n+1$, retaining the factor $e^{-\lambda_0}$ in the
initial tail term gives \eqref{eq:tailrecurrence}.

\end{proof}

\subsection{Pullback absorbing ball}

\begin{lemma}\label{lem:scalar}
Let $\Omega_0$ be the invariant set of full measure from
Lemma~\ref{lem:fullset}, and let $L_{1,j}$ and $L_{2,j}$ be as in
Lemma~\ref{lem:unit}. Let $\lambda_0$ be the decay rate in
\eqref{eq:energyineq}, and let $h_*$ be the threshold from
Lemma~3.2 corresponding to the choice of $\theta$ in Proposition~3.6.
Choose $\varepsilon_0>0$ as in \eqref{eq:Mchoice}, and let $F_j$
be given by \eqref{eq:forcing}.
Then for every $\omega\in\Omega_0$ and every $\varepsilon>0$, there is
a finite constant $c_\varepsilon(\omega)\ge1$ such that, for
$n,m\in\mathbb Z$ with $n\ge m$,
\begin{align}\label{eq:kernelestimate}
 \prod_{j=m}^{n-1}L_{1,j}
 &\le c_\varepsilon(\omega)
 \exp\!\Bigl(
 -\bigl[\lambda_0-
   (1+h_*^{-p}\E[w_\omega(0,2)])\log(1+\varepsilon_0)\bigr](n-m)
 +\varepsilon(|n|+|m|)\Bigr)\nonumber\\
 &\le c_\varepsilon(\omega)
 e^{-\frac{\lambda_0}{2}(n-m)+\varepsilon(|n|+|m|)}.
\end{align}
Moreover, $\log L_{2,n}=o(|n|)$ as $|n|\to\infty$, and
\begin{equation}\label{eq:Rn}
 1\le
 \sum_{j=-\infty}^{n-1}
 \left(\prod_{\ell=j+1}^{n-1}L_{1,\ell}\right)L_{2,j}F_j
 \le c_\varepsilon(\omega)e^{\varepsilon|n|},
 \qquad n\in\mathbb Z.
\end{equation}
An empty product is understood to be $1$.
\end{lemma}

\begin{proof}
By Lemma~\ref{lem:fullset}, as $|k|\to\infty$,
\begin{align*}
 \int_{-1}^{k-1}w_{\vartheta_s\omega}(0,2)\,\dd s
 &=\int_0^{k-1}w_{\vartheta_s\omega}(0,2)\,\dd s
   +\int_{-1}^{0}w_{\vartheta_s\omega}(0,2)\,\dd s
 =k\,\E[w_\omega(0,2)]+o(|k|).
\end{align*}
Consequently, for every $\varepsilon>0$, there exists a finite
constant $c_\varepsilon(\omega)\ge0$ such that, for all $k\in\mathbb Z$,
\[
 h_*^{-p}\log(1+\varepsilon_0)
 \left|
 \int_{-1}^{k-1}w_{\vartheta_s\omega}(0,2)\,\dd s
 -k\,\E[w_\omega(0,2)]
 \right|
 \le c_\varepsilon(\omega)+\varepsilon|k|,
\]
from which and the definition of $L_{1,j}$, we deduce that
\begin{align*}
 &\log\!\left(\prod_{j=m}^{n-1}L_{1,j}\right)
=-\lambda_0(n-m)+(n-m)\log(1+\varepsilon_0)
 +h_*^{-p}\log(1+\varepsilon_0)
     \int_{m-1}^{n-1}w_{\vartheta_s\omega}(0,2)\,\dd s\\
 &\le -\bigl[\lambda_0-
   (1+h_*^{-p}\E[w_\omega(0,2)])
   \log(1+\varepsilon_0)\bigr](n-m)
 +2c_\varepsilon(\omega)+\varepsilon(|n|+|m|).
\end{align*}
Moreover, using \eqref{eq:Mchoice} yields
\eqref{eq:kernelestimate}.

The second limit in Lemma~\ref{lem:fullset} gives
$\int_{n-1}^{n}w_{\vartheta_s\omega}(0,2)\,\dd s=o(|n|)$.
Thus
\begin{align*}
 \log L_{2,n}
 &=\log c_{\varepsilon_0}
   +\log\!\left(2+h_*^{-p}\int_{n-1}^{n}
              w_{\vartheta_s\omega}(0,2)\,\dd s\right)\\
 &\quad+\left(3+h_*^{-p}\int_{n-1}^{n}
              w_{\vartheta_s\omega}(0,2)\,\dd s\right)
              \log(1+\varepsilon_0)
 =o(|n|).
\end{align*}
This together with Assumption~H4 yields, for every $\eta>0$,
\[
 L_{2,j}F_j\le c_\eta(\omega)e^{\eta|j|},
 \qquad j\in\mathbb Z.
\]
Fix $\varepsilon>0$ and choose
$0<\eta<\min\{\lambda_0/4,\varepsilon/3\}$.
For $j\le n-1$, we have
$|j+1|\le |n|+(n-j-1)$ and
$|j|\le |n|+(n-j-1)+1$.
Applying \eqref{eq:kernelestimate} with $m=j+1$ gives
\begin{align*}
 \left(\prod_{\ell=j+1}^{n-1}L_{1,\ell}\right)L_{2,j}F_j
 &\le c_\eta(\omega)
 \exp\!\left(
 -\frac{\lambda_0}{2}(n-j-1)
 +\eta(|n|+|j+1|+|j|)
 \right)\\
 &\le c_\eta(\omega)e^{3\eta|n|}
       e^{-(\frac{\lambda_0}{2}-2\eta)(n-j-1)}.
\end{align*}
Summing the geometric series, we obtain
\[
 \sum_{j=-\infty}^{n-1}
 \left(\prod_{\ell=j+1}^{n-1}L_{1,\ell}\right)L_{2,j}F_j
 \le
 \frac{c_\eta(\omega)e^{3\eta|n|}}
      {1-e^{-(\frac{\lambda_0}{2}-2\eta)}}
 \le c_\varepsilon(\omega)e^{\varepsilon|n|}.
\]
For $j=n-1$, the empty-product convention gives
$\prod_{\ell=n}^{n-1}L_{1,\ell}=1$. Hence
\begin{align*}
 \sum_{j=-\infty}^{n-1}
 \left(\prod_{\ell=j+1}^{n-1}L_{1,\ell}\right)L_{2,j}F_j
 &\ge \left(\prod_{\ell=n}^{n-1}L_{1,\ell}\right)
       L_{2,n-1}F_{n-1}
 =L_{2,n-1}F_{n-1}\ge 1.
\end{align*}
This completes the proof.
\end{proof}

For integers $n\ge m$, iterating \eqref{eq:energyrecurrence} yields
\begin{align}
 \mathcal V(u^N(n),v^N(n))
 &\le \left(\prod_{j=m}^{n-1}L_{1,j}\right)
       \mathcal V(u^N(m),v^N(m))
+\sum_{j=-\infty}^{n-1}
       \left(\prod_{\ell=j+1}^{n-1}
       L_{1,\ell}\right)L_{2,j}F_j,
 \label{eq:globalinteger}
\end{align}
where the series on the right-hand side is finite by \eqref{eq:Rn}.
For $t\in\R$, set $n=\lfloor t\rfloor$ and define the energy
bound $\mathscr R(t,\omega)$ and the associated ball $B(t,\omega)$ by
\begin{equation}\label{eq:radiusabs}
\begin{aligned}
 \mathscr R(t,\omega)
 &:=2L_{2,n}\left[
       1+F_n+\sum_{j=-\infty}^{n-1}
       \left(\prod_{\ell=j+1}^{n-1}L_{1,\ell}\right)L_{2,j}F_j
       \right],\\
 B(t,\omega)
 &:=\left\{x\in\HH:
       \norm{x}_{\HH}^2\le c_0^{-1}\mathscr R(t,\omega)\right\},
\end{aligned}
\end{equation}
where $c_0>0$ is the constant in the lower bound of
\eqref{eq:coercivity}.

Fix $\omega\in\Omega_0$. Let $\varepsilon>0$ and set
$n=\lfloor t\rfloor$. Applying Lemma~\ref{lem:scalar} and
Assumption~H4 with rate $\varepsilon/3$, we have
\begin{equation}\label{eq:radiusabs-0}
 L_{2,n}\le c_\varepsilon(\omega)e^{\varepsilon|n|/3},
 \qquad
 1+F_n+\sum_{j=-\infty}^{n-1}
 \left(\prod_{\ell=j+1}^{n-1}L_{1,\ell}
 \right)L_{2,j}F_j
 \le c_\varepsilon(\omega)e^{\varepsilon|n|/3}.
\end{equation}
It follows from \eqref{eq:radiusabs} and $|n|\le |t|+1$ that
\begin{equation}\label{eq:radiusabs-1}
 \mathscr R(t,\omega)
 \le c_\varepsilon(\omega)e^{2\varepsilon|n|/3}
 \le c_\varepsilon(\omega)e^{\varepsilon|t|},
 \qquad t\in\R.
\end{equation}
For $x=(u,v)\in\HH$, using the upper bound in \eqref{eq:coercivity} and
$\sum_i |u_i|^4\le \norm{u}_2^4\le \norm{x}_{\HH}^4$, we have
\begin{equation}\label{eq:energytempered}
 \mathcal V(x)\le c_1\bigl(\norm{x}_{\HH}^2+\norm{x}_{\HH}^4\bigr).
\end{equation}
By the definition of $B(t,\omega)$ in \eqref{eq:radiusabs} and \eqref{eq:radiusabs-1}, for every
$\varepsilon>0$,
\begin{equation}\label{eq:energytempered-00}
 \sup_{x\in B(t,\omega)}\mathcal V(x)
 \le c_1\bigl(c_0^{-1}\mathscr R(t,\omega)
             +c_0^{-2}\mathscr R(t,\omega)^2\bigr)
 \le c_\varepsilon(\omega)e^{\varepsilon|t|},
 \qquad t\in\R.
\end{equation}
Now let $t-s\ge2$ and set $k=\lfloor s\rfloor$,
$m=\lceil s\rceil$, and $n=\lfloor t\rfloor$. Then
$s\le m\le n\le t$. Applying \eqref{eq:partialenergy} on $[s,m]$
and $[n,t]$ and \eqref{eq:globalinteger} on $[m,n]$, we obtain
\begin{align}
 &\mathcal V(u^N(t),v^N(t))
\le L_{2,n}\bigl(\mathcal V(u^N(n),v^N(n))+F_n\bigr)
 \notag\\
 &\le L_{2,n}\left(\prod_{j=m}^{n-1}L_{1,j}\right)L_{2,k}
       \bigl(\mathcal V(u^N(s),v^N(s))+F_k\bigr)
+L_{2,n}\left[
       F_n+\sum_{j=-\infty}^{n-1}
       \left(\prod_{\ell=j+1}^{n-1}L_{1,\ell}\right)L_{2,j}F_j
       \right]
\nonumber\\
 &\le c_\varepsilon(\omega)
       e^{-\frac{\lambda_0}{2}(t-s)+\varepsilon(|t|+|s|)}
       \bigl(\mathcal V(u^N(s),v^N(s))+F_{k}\bigr)+\tfrac12\mathscr R(t,\omega),\label{eq:realpatch}
\end{align}
where in the last inequality, we bound the coefficient of
$\mathcal V(u^N(s),v^N(s))+F_k$ by applying
\eqref{eq:kernelestimate} and \eqref{eq:radiusabs-0} with rate
$\varepsilon/3$ and using $n-m\ge t-s-2$, $|n|\le |t|+1$, and
$|m|,|k|\le |s|+1$. The remaining term is bounded by
$\mathscr R(t,\omega)/2$ by \eqref{eq:radiusabs}.
The constants in \eqref{eq:realpatch} are independent of $N$.

Moreover,
define the family of closed balls by
\begin{equation}\label{eq:absorber}
 \cB(\tau,\omega):=B(\tau,\vartheta_{-\tau}\omega),
 \qquad (\tau,\omega)\in\mathbb R\times\Omega_0.
\end{equation}
The coefficients $L_{1,j}$ and $L_{2,j}$ are measurable in
$\omega$. Hence the series in \eqref{eq:radiusabs} and
$\mathscr R$ are jointly measurable in their respective
variables. For each $x\in\HH$,
\[
\inf_{y\in\cB(\tau,\omega)}\norm{x-y}_{\HH}
:= \max\!\left\{0,\norm{x}_{\HH}
   -\sqrt{c_0^{-1}\mathscr R(\tau,\vartheta_{-\tau}\omega)}
 \right\},
\]
so $\cB$ is a jointly measurable family of closed balls. Moreover,
using $\cB(\tau+s,\vartheta_s\omega)
 =B(\tau+s,\vartheta_{-\tau}\omega)$, \eqref{eq:radiusabs} and the bound \eqref{eq:radiusabs-1} with rate $\varepsilon/2$,
we obtain
\begin{align*}
 e^{-\varepsilon|s|}
 \sup_{x\in\cB(\tau+s,\vartheta_s\omega)}\norm{x}_{\HH}^2
 &\le c_0^{-1}e^{-\varepsilon|s|}
       \mathscr R(\tau+s,\vartheta_{-\tau}\omega)\\
 &\le c_0^{-1}c_{\varepsilon/2}(\vartheta_{-\tau}\omega)
       e^{\varepsilon|\tau|/2}e^{-\varepsilon|s|/2}
\longrightarrow 0
 \qquad\text{as } |s|\to\infty.
\end{align*}
Thus $\cB\in\cD$ by Definition~\ref{def:universe}.

Finally, fix $(\tau,\omega)$ and let $(D_N)$ be a family of initial
sets satisfying the temperedness condition in
Definition~\ref{def:universe} uniformly in $N$. By \eqref{eq:energytempered} and Assumption~H4, we obtain
\begin{align}\label{eq:absorber-01}
0
&\le e^{-\varepsilon r}
 \left[
 \sup_N\sup_{x\in D_N(\tau-r,\vartheta_{-r}\omega)}\mathcal V(x)
 +F_{\lfloor\tau-r\rfloor}
 \right]\nonumber\\
&\le c e^{-\varepsilon r/2}
 \left[
 e^{-\varepsilon r/2}
 \sup_N\sup_{x\in D_N(\tau-r,\vartheta_{-r}\omega)}
 \norm{x}_{\HH}^{2}
 \right]\\
&\quad+c
 \left[
 e^{-\varepsilon r/2}
 \sup_N\sup_{x\in D_N(\tau-r,\vartheta_{-r}\omega)}
 \norm{x}_{\HH}^{2}
 \right]^2
 +c_{\varepsilon/2}e^{(\varepsilon/2)
 (|\tau|+1)}
 e^{-\varepsilon r/2}
\rightarrow 0~~~~\text{as } r\to\infty,
\nonumber
\end{align}
where we have used $|\lfloor\tau-r\rfloor|\le r+|\tau|+1$.
Choose $0<\varepsilon<\lambda_0/4$. Applying
\eqref{eq:realpatch} with $t=\tau$, $s=\tau-r$, and driving
sample $\vartheta_{-\tau}\omega$, from \eqref{eq:absorber-01} and $|\tau-r|\le|\tau|+r$ we deduce that, for all sufficiently large $r$,
\begin{align*}
&\sup_N\sup_{x\in D_N(\tau-r,\vartheta_{-r}\omega)}
 \mathcal V\bigl(U^N(\tau,\tau-r;\vartheta_{-\tau}\omega)x\bigr)\\
&\quad\le \tfrac12\mathscr R(\tau,\vartheta_{-\tau}\omega)
 +c_\varepsilon(\vartheta_{-\tau}\omega)
  e^{-\frac{\lambda_0}{2}r+\varepsilon(|\tau|+|\tau-r|)}
 \left[
  \sup_N\sup_{x\in D_N(\tau-r,\vartheta_{-r}\omega)}\mathcal V(x)
  +F_{\lfloor\tau-r\rfloor}
 \right]\\
&\quad\le \tfrac12\mathscr R(\tau,\vartheta_{-\tau}\omega)
 +c_\varepsilon(\vartheta_{-\tau}\omega)e^{2\varepsilon|\tau|}
  e^{-(\frac{\lambda_0}{2}-\varepsilon)r}
 \left[
  \sup_N\sup_{x\in D_N(\tau-r,\vartheta_{-r}\omega)}\mathcal V(x)
  +F_{\lfloor\tau-r\rfloor}
 \right]\\
&\quad\le \tfrac12\mathscr R(\tau,\vartheta_{-\tau}\omega)
 +c\,e^{-(\frac{\lambda_0}{2}-2\varepsilon)r},
\end{align*}
with $C$ independent of $N$ and $r$.
Since $\lambda_0/2-2\varepsilon>0$, the exponential term on the
right-hand side is bounded by $\tfrac12\mathscr R(\tau,\vartheta_{-\tau}\omega)$
for all sufficiently large $r$.

By the lower bound in \eqref{eq:coercivity}, for all sufficiently
large $r$, every $N$, and every
$x\in D_N(\tau-r,\vartheta_{-r}\omega)$, it holds that
\begin{align*}
 c_0\norm{U^N(\tau,\tau-r;\vartheta_{-\tau}\omega)x}_{\HH}^{2}
 &\le \mathcal V\bigl(U^N(\tau,\tau-r;\vartheta_{-\tau}
 \omega)x\bigr)
 \le \mathscr R(\tau,\vartheta_{-\tau}\omega).
\end{align*}
Thus, according to the definitions of $\cB(\tau,\omega)$ and $B(t,\omega)$
in \eqref{eq:absorber} and \eqref{eq:radiusabs}, respectively,
\[
 U^N(\tau,\tau-r;\vartheta_{-\tau}\omega)
 D_N(\tau-r,\vartheta_{-r}\omega)
 \subseteq \cB(\tau,\omega).
\]
Thanks to the pullback identity \eqref{eq:pullbackidentity}, there exists an absorption
time $r_0>0$, independent of $N$, such that for every $r\ge r_0$
and every $N\in\mathbb N_0\cup\{\infty\}$,
\begin{align*}
 \varphi^N(r,\tau-r,\vartheta_{-r}\omega)
 D_N(\tau-r,\vartheta_{-r}\omega)
 &= U^N(\tau,\tau-r;\vartheta_{-\tau}\omega)
    D_N(\tau-r,\vartheta_{-r}\omega)
 \subseteq \cB(\tau,\omega).
\end{align*}
Therefore $\cB$ is a common closed random pullback absorbing ball
for the lattice system \eqref{eq:model} and all its finite truncations.

\section{Random pullback attractors}\label{sec:attractors}

\subsection{Uniform tail estimates and pullback asymptotic compactness}

\begin{proposition}\label{prop:tails}
Fix $t\in\R$ and $\omega\in\Omega_0$. Let $(D_N)$ be a family of
initial sets, where $D_N(s,\omega)$ is a nonempty bounded subset
of $\HH_N$ for each $s\le t$ and $N\in\mathbb N_0\cup\{\infty\}$,
with $\HH_\infty=\HH$. Assume that, for every $\eta>0$,
\[
 \lim_{s\to-\infty} e^{-\eta|s|}
 \sup_N\sup_{x\in D_N(s,\omega)}\norm{x}_{\HH_N}^2=0.
\]
Then
\begin{equation}\label{eq:tailclaim}
 \lim_{K\to\infty}\limsup_{s\to-\infty}
 \sup_N\sup_{x\in D_N(s,\omega)}
 \sum_{|i|\ge 2K}
 \left(
   |u_i^N(t;s,x)|^2+\sigma^{-1}|v_i^N(t;s,x)|^2
 \right)=0,
\end{equation}
where the finite-lattice solutions are extended by zero outside
the truncation domain.
\end{proposition}

\begin{proof}
Fix $t\in\R$ and $\omega\in\Omega_0$. Set $n=\lfloor t\rfloor$,
and, for $s$ sufficiently negative, set $k=\lfloor s\rfloor$ and
$m=\lceil s\rceil$, so that $k\le s\le m\le k+1$ and $m\le n$.
All solutions below are driven by $\omega$.

First, by the assumption on $(D_N)$ with rate $\eta/4$ and \eqref{eq:energytempered}, we have for every $\eta>0$,
\begin{align*}
 \sup_N\sup_{x\in D_N(s,\omega)}\mathcal V(x)
 &\le c_1\left[
 \sup_N\sup_{x\in D_N(s,\omega)}\norm{x}_{\HH_N}^2
 +\left(
 \sup_N\sup_{x\in D_N(s,\omega)}\norm{x}_{\HH_N}^2
 \right)^2
 \right]
\le c_{\eta,\omega}e^{\eta|s|/2}
\end{align*}
for all sufficiently negative $s$. Applying \eqref{eq:partialenergy}
on $[s,m]$ and \eqref{eq:radiusabs-0} with $\varepsilon=3\eta/2$ therefore yields
\begin{align}\label{eq:tails-energy-at-j-0}
 &\sup_N\sup_{x\in D_N(s,\omega)}
   \mathcal V\bigl(U^N(m,s;\omega)x\bigr)
 \le
 L_{2,k}\left(
 \sup_N\sup_{x\in D_N(s,\omega)}\mathcal V(x)+F_k
 \right)\nonumber\\
 &\le
 C_{\eta,\omega}e^{\eta|k|/2}
 \left(e^{\eta|s|/2}+e^{\eta|k|/2}\right)
 \le C_{\eta,\omega}e^{\eta|m|}.
\end{align}
For $m\le j\le n$, in view of
\eqref{eq:globalinteger}-\eqref{eq:radiusabs}
and $L_{2,j}\ge1$,
it holds that
\begin{equation}\label{eq:tails-energy-at-j}
 \mathcal V\bigl(U^N(j,s;\omega)x\bigr)+F_j
 \le
 \left(\prod_{\ell=m}^{j-1}L_{1,\ell}\right)
 \mathcal V\bigl(U^N(m,s;\omega)x\bigr)
 +\tfrac12\mathscr R(j,\omega).
\end{equation}
Notice that
\[
 \left(\prod_{\ell=j+1}^{n-1}L_{1,\ell}\right)
 \left(\prod_{\ell=m}^{j-1}L_{1,\ell}\right)
 =\frac{1}{L_{1,j}}\prod_{\ell=m}^{n-1}L_{1,\ell},
 \qquad m\le j<n.
\]
Iterating \eqref{eq:tailrecurrence} from $m$ to $n$, inserting
\eqref{eq:tails-energy-at-j}, and using $0\le\rho_i\le1$ and $V\ge0$
give
\begin{align}
 &\sum_i\rho_i V\bigl(u_i^N(n;s,x),v_i^N(n;s,x)\bigr)
 \notag\\
 &\quad\le
 \left(\prod_{j=m}^{n-1}L_{1,j}\right)
 \sum_i\rho_i V\bigl(u_i^N(m;s,x),v_i^N(m;s,x)\bigr)
 \notag\\
 &\qquad+
 \sum_{j=m}^{n-1}
 \left(\prod_{\ell=j+1}^{n-1}L_{1,\ell}\right)
 \left[
 L_{2,j}F_{K,j}
 +\frac{L_{2,j}^2}{K}
 \left(\mathcal V\bigl(U^N(j,s;\omega)x\bigr)+F_j\right)
 \right]
 \notag\\
 &\quad\le
 \left(\prod_{j=m}^{n-1}L_{1,j}\right)
 \mathcal V\bigl(U^N(m,s;\omega)x\bigr)
 \notag\\
 &\qquad+
 \sum_{j=m}^{n-1}
 \left(\prod_{\ell=j+1}^{n-1}L_{1,\ell}\right)
 \Biggl[
 L_{2,j}F_{K,j}
 +\frac{L_{2,j}^2}{K}
 \left(\prod_{\ell=m}^{j-1}L_{1,\ell}\right)
 \mathcal V\bigl(U^N(m,s;\omega)x\bigr)
 +\frac{L_{2,j}^2}{2K}\mathscr R(j,\omega)
 \Biggr]
 \notag\\
 &\quad\le
 \left(\prod_{j=m}^{n-1}L_{1,j}\right)
 \mathcal V\bigl(U^N(m,s;\omega)x\bigr)
 \left(1+\frac1K\sum_{j=m}^{n-1}\frac{L_{2,j}^2}{L_{1,j}}\right)
 \notag\\
 &\qquad+
 \sum_{j=-\infty}^{n-1}
 \left(\prod_{\ell=j+1}^{n-1}L_{1,\ell}\right)
 \left[
 L_{2,j}F_{K,j}
 +\frac{L_{2,j}^2}{2K}\mathscr R(j,\omega)
 \right]:=I_{1}+I_{2}.
 \label{eq:tailiterate}
\end{align}

To estimate $I_1$, fix $0<\eta<\lambda_0/6$. Since $L_{1,j}\ge e^{-\lambda_0}$
and $K\ge1$, the bound for $L_{2,j}$ gives
\[
 1+\frac1K\sum_{j=m}^{n-1}\frac{L_{2,j}^2}{L_{1,j}}
 \le 1+c_{\eta,\omega}\sum_{j=m}^{n-1}e^{\eta|j|}
 \le c_{\eta,n,\omega}(1+|m|)e^{\eta|m|}.
\]
Combining \eqref{eq:tails-energy-at-j-0} and the preceding sum
estimate with \eqref{eq:kernelestimate}, and using
$n-m=n+|m|$ for $m<0$, we conclude that
\begin{align}
 0\le I_1\le c_{\eta,n,\omega}(1+|m|)
 e^{-(\lambda_0/2-3\eta)|m|}
 \longrightarrow 0
 \qquad (s\to-\infty),
 \label{eq:tailiterate-1}
\end{align}
uniformly in $N$, $K$, and $x\in D_N(s,\omega)$.

We next show that $I_2\to0$ as $K\to\infty$. By
\eqref{eq:tailforcing} and \eqref{eq:forcing}, $0\le F_{K,j}\le F_j$.
For each fixed $j$, the assumptions
$g,\ell\in L^2([j,j+1];\ell^2)$ and $\mathbf a\in\ell^2$ imply
that $F_{K,j}\to0$ as $K\to\infty$.
Applying the subexponential bounds in \eqref{eq:radiusabs-0}
and \eqref{eq:radiusabs-1} at rate $\eta/3$ to each factor gives
\[
 L_{2,j}F_j+\tfrac12 L_{2,j}^2\mathscr R(j,\omega)
 \le c_{\eta,\omega}e^{\eta|j|}.
\]
Thus, for $j<n$ and $K\ge1$, in view of
\eqref{eq:kernelestimate}, we have
\begin{align}
 &\left(\prod_{\ell=j+1}^{n-1}L_{1,\ell}\right)
 \left[
 L_{2,j}F_{K,j}+\frac{L_{2,j}^2}{2K}\mathscr R(j,\omega)
 \right]\notag\\
 &\quad\le c_{\eta,\omega}
 e^{-\frac{\lambda_0}{2}(n-j-1)+\eta(|n|+|j+1|+|j|)}
\le c_{\eta,n,\omega}
 e^{-(\lambda_0/2-2\eta)(n-j-1)},
 \label{eq:taildomination}
\end{align}
where the last inequality uses
$|n|+|j+1|+|j|\le 3|n|+1+2(n-j-1)$.
Since $\lambda_0/2-2\eta>0$, the right-hand side of
\eqref{eq:taildomination} is summable in $j$ and independent of $K$.
Each summand of $I_2$ tends to zero as $K\to\infty$, so using the dominated
convergence yields $I_2\to0$.
We therefore conclude from \eqref{eq:tailiterate}-\eqref{eq:tailiterate-1} that
\begin{equation}\label{eq:integer-tail-limit}
 \lim_{K\to\infty}\limsup_{s\to-\infty}
 \sup_N\sup_{x\in D_N(s,\omega)}
 \sum_i\rho_i V\bigl(u_i^N(n;s,x),v_i^N(n;s,x)\bigr)=0.
\end{equation}
Finally, taking $j=n$ in \eqref{eq:tails-energy-at-j} and using the
uniform decay of $I_1$ as $s\to-\infty$, we obtain
\begin{align}
 &\limsup_{s\to-\infty}\sup_N\sup_{x\in D_N(s,\omega)}
 \left[\mathcal V\bigl(U^N(n,s;\omega)x\bigr)+F_n\right]
 \nonumber\\
 &\le
 \limsup_{s\to-\infty}\sup_N\sup_{x\in D_N(s,\omega)}
 \left(\prod_{\ell=m}^{n-1}L_{1,\ell}\right)
 \mathcal V\bigl(U^N(m,s;\omega)x\bigr)
 +\tfrac12\mathscr R(n,\omega)
 =\tfrac12\mathscr R(n,\omega).
 \label{eq:realtailbound-0}
\end{align}
Applying \eqref{eq:partialtail} on $[n,t]$ and \eqref{eq:integer-tail-limit}-\eqref{eq:realtailbound-0}, we deduce that
\begin{align}
 &\limsup_{s\to-\infty}\sup_N\sup_{x\in D_N(s,\omega)}
 \sum_i\rho_i V\bigl(u_i^N(t;s,x),v_i^N(t;s,x)\bigr)\notag\\
 &\quad\le
 L_{2,n}\limsup_{s\to-\infty}\sup_N\sup_{x\in D_N(s,\omega)}
 \sum_i\rho_i V\bigl(u_i^N(n;s,x),v_i^N(n;s,x)\bigr)
 \notag\\
 &\qquad+L_{2,n}F_{K,n}+\frac{L_{2,n}^2}{2K}\mathscr R(n,\omega)
 \longrightarrow0 \qquad (K\to\infty).
 \label{eq:realtailbound}
\end{align}
Since $\rho_i=1$ for $|i|\ge2K$, the estimate
$V(s,r)\ge c_0(s^2+\sigma^{-1}r^2+s^4)$, with
$c_0=\min\{D_2,\sigma/4,\xi/8\}>0$, gives
\[
 \sum_{|i|\ge2K}
 \left(|u_i^N(t;s,x)|^2+\sigma^{-1}|v_i^N(t;s,x)|^2\right)
 \le c_0^{-1}\sum_i\rho_i
 V\bigl(u_i^N(t;s,x),v_i^N(t;s,x)\bigr).
\]
Combining this inequality with \eqref{eq:realtailbound} proves
\eqref{eq:tailclaim}.
\end{proof}

\begin{corollary}\label{cor:compact}
Let $t$, $\omega$, and $(D_N)$ be as in Proposition~\ref{prop:tails}.
For any sequence $s_j\le t$ with $s_j\to-\infty$, any sequence
$N_j\in\mathbb N_0\cup\{\infty\}$, and any choice of
$x_j\in D_{N_j}(s_j,\omega)$, the sequence
\[
 \bigl(U^{N_j}(t,s_j;\omega)x_j\bigr)_{j\ge1}
\]
admits a strongly convergent subsequence in $\HH$.
In particular, the solution processes $U^N$ are pullback
asymptotically compact uniformly in $N$.
\end{corollary}

\begin{proof}
Set $y_j=U^{N_j}(t,s_j;\omega)x_j$ and $n=\lfloor t\rfloor$.
Since $s_j\to-\infty$, we have $s_j\le n$ for all sufficiently
large $j$. According to \eqref{eq:coercivity},
\eqref{eq:partialenergy} on $[n,t]$, and \eqref{eq:realtailbound-0}, it holds that
\begin{align*}
 &c_0\limsup_{j\to\infty}\norm{y_j}_{\HH}^2
\le \limsup_{j\to\infty}\mathcal V(y_j)\\
 &\le L_{2,n}\limsup_{j\to\infty}
 \left[
 \mathcal V\bigl(U^{N_j}(n,s_j;\omega)x_j\bigr)+F_n
 \right]
 \le \tfrac12 L_{2,n}\mathscr R(n,\omega)<\infty.
\end{align*}
Thus $(y_j)$ is bounded in $\HH$. For integers $K\ge2$,
by the definition of $P_{2K-1}$ and \eqref{eq:tailclaim}, we have
\begin{align*}
 &\lim_{K\to\infty}\limsup_{j\to\infty}
 \norm{y_j-P_{2K-1}y_j}_{\HH}^2\\
 &\quad=
 \lim_{K\to\infty}\limsup_{j\to\infty}
 \sum_{|i|\ge2K}
 \left(
 |u_i^{N_j}(t;s_j,x_j)|^2
 +\sigma^{-1}|v_i^{N_j}(t;s_j,x_j)|^2
 \right)=0.
\end{align*}
Given $\varepsilon>0$, choose $K$ sufficiently large that
\[
 \limsup_{j\to\infty}\norm{y_j-P_{2K-1}y_j}_{\HH}^2
 <\frac{\varepsilon^2}{4}.
\]
Then there exists $j_0$ such that
$\norm{y_j-P_{2K-1}y_j}_{\HH}<\varepsilon/2$
for every $j\ge j_0$.

Moreover,
since
$\sup_{j\ge1}\norm{P_{2K-1}y_j}_{\HH}
 \le \sup_{j\ge1}\norm{y_j}_{\HH}<\infty$
and $\operatorname{Ran}P_{2K-1}$ is finite-dimensional, there exist
$z_1,\ldots,z_M\in\operatorname{Ran}P_{2K-1}$ such that
$\min_{1\le q\le M}\norm{P_{2K-1}y_j-z_q}_{\HH}
 <\frac{\varepsilon}{2}$
for every $j\ge1$.
Hence, for $j\ge j_0$, the triangle inequality gives
\[
 \min_{1\le q\le M}\norm{y_j-z_q}_{\HH}
 \le \norm{y_j-P_{2K-1}y_j}_{\HH}
     +\min_{1\le q\le M}\norm{P_{2K-1}y_j-z_q}_{\HH}
 <\varepsilon.
\]
The balls of radius $\varepsilon$ centered at $z_1,\ldots,z_M$
cover $\{y_j:j\ge j_0\}$. Taking $y_1,\ldots,y_{j_0-1}$ as
additional centers gives a finite cover of $\{y_j:j\ge1\}$ by
balls of radius $\varepsilon$. Since $\varepsilon>0$ is arbitrary,
$\{y_j:j\ge1\}$ is totally bounded. By completeness of $\HH$,
the closure of
$\{y_j:j\ge1\}$ in $\HH$ is compact.
Consequently, there exist a subsequence $(y_{j_\ell})$ and a point
$y_\ast\in\HH$ such that
$\lim_{\ell\to\infty}\norm{
y_{j_\ell}-y_\ast}_{\HH}=0$.
Therefore, $(y_j)$ admits a strongly convergent subsequence in $\HH$.
\end{proof}

\subsection{Random pullback attractors}

In this subsection, we construct invariant, jointly measurable
pullback attractors for the lattice system \eqref{eq:model} and
its finite truncations.

\begin{lemma}\label{lem:midpoint}
Fix $t\in\mathbb R$ and $\omega\in\Omega_0$, and let $(D_N)$ be a
uniformly tempered family of initial sets. Let $s_j\le t$ with
$s_j\to-\infty$, and for each $j$ choose
$N_j\in\mathbb N_0\cup\{\infty\}$ and
$x_j\in D_{N_j}(s_j,\vartheta_{s_j}\omega)$. Set
\[
 k_j=\left\lfloor\frac{t-s_j}{2}\right\rfloor,
 \qquad r_j=t-k_j.
\]
Then $k_j\to\infty$ and
$U^{N_j}(r_j,s_j;\omega)x_j\in P_{N_j}B(r_j,\omega)$
for all sufficiently large $j$.
Here $B$ is defined in \eqref{eq:radiusabs}, with the conventions
$U^\infty=U$ and $P_\infty=\mathrm{Id}_{\HH}$.
\end{lemma}

\begin{proof}
Since $s_j\to-\infty$, the definition of $k_j$ implies that $k_j\to\infty$.
Moreover,
$\frac{t+s_j}{2}\le r_j<\frac{t+s_j}{2}+1$,
and hence
\[
 r_j-s_j\ge\frac{t-s_j}{2}\longrightarrow\infty,
 \qquad
 |r_j|+|s_j|\le\frac32|s_j|+\frac12|t|+1.
\]
Recall that $(D_N)$ is a
uniformly tempered family of initial sets.
Then
$\|x_j\|_{\HH}^{2}\le e^{\eta|s_j|/2}$
for all sufficiently large $j$, uniformly in $N_j$ and
$x_j\in D_{N_j}(s_j,\vartheta_{s_j}\omega)$.
Combining \eqref{eq:energytempered} with
\eqref{eq:radiusabs-0} at $\varepsilon=3\eta$, and using
$|\lfloor s_j\rfloor|\le |s_j|+1$, we obtain
\begin{align}\label{eq:omegalimit-0}
 \mathcal V(x_j)+F_{\lfloor s_j\rfloor}
 &\le c_1\bigl(\norm{x_j}_{\HH}^{2}+\norm{x_j}_{\HH}^{4}\bigr)
      +c_{3\eta}(\omega)e^{\eta|\lfloor s_j\rfloor|}\nonumber\\
 &\le c_1\bigl(e^{\eta|s_j|/2}+e^{\eta|s_j|}\bigr)
      +c_{3\eta}(\omega)e^{\eta(|s_j|+1)}
 \le c_\eta(\omega)e^{\eta|s_j|}.
\end{align}
For all sufficiently large $j$, we have $r_j-s_j\ge2$ and $s_j<0$.
Applying \eqref{eq:realpatch} on $[s_j,r_j]$ and \eqref{eq:omegalimit-0} yields
\begin{align*}
 \mathcal V\bigl(U^{N_j}(r_j,s_j;\omega)x_j\bigr)
 &\le \frac12\mathscr R(r_j,\omega)
 +c_\varepsilon(\omega)
 e^{-\frac{\lambda_0}{2}(r_j-s_j)
    +\varepsilon(|r_j|+|s_j|)}
 \bigl(\mathcal V(x_j)+F_{\lfloor s_j\rfloor}\bigr)\\
 &\le \frac12\mathscr R(r_j,\omega)
 +C_{\varepsilon,\eta,t}(\omega)
 e^{-\left(\frac{\lambda_0}{4}
           -\frac{3\varepsilon}{2}-\eta\right)|s_j|}.
\end{align*}
Choose $\varepsilon,\eta>0$ such that
$\frac{3\varepsilon}{2}+\eta<\frac{\lambda_0}{4}$.
The exponential term then tends to zero uniformly in $N_j$ and
$x_j$. Since $\mathscr R(r_j,\omega)\ge2$ by \eqref{eq:radiusabs},
it follows from \eqref{eq:coercivity} that
\[
 c_0\norm{U^{N_j}(r_j,s_j;\omega)x_j}_{\HH}^{2}
 \le\mathcal V\bigl(U^{N_j}(r_j,s_j;\omega)x_j\bigr)
 \le\mathscr R(r_j,\omega)
\]
for all sufficiently large $j$. Thus
$U^{N_j}(r_j,s_j;\omega)x_j\in
B(r_j,\omega)\cap\HH_{N_j}=
P_{N_j}B(r_j,\omega)$ for all sufficiently large $j$.

\end{proof}

\begin{proposition}\label{prop:attractorconstruction}
For $t\in\R$ and $\omega\in\Omega_0$, define
\begin{equation}\label{eq:omegalimit}
 A(t,\omega):=\bigcap_{m=1}^{\infty}
 \overline{\bigcup_{n\ge m}
 U(t,t-n;\omega)B(t-n,\omega)}^{\HH}.
\end{equation}
Then $A(t,\omega)$ is a nonempty compact subset of $\HH$.
Moreover, $x_\ast\in A(t,\omega)$ if and only if there exist a sequence
$(n_j)$ of positive integers with $n_j\to\infty$ and points
$x_j\in B(t-n_j,\omega)$ such that
$U(t,t-n_j;\omega)x_j\rightarrow x_\ast$
in $\HH$.

Let $D\in\cD$, and let $(s_j)$ be any sequence of real numbers
with $s_j\le t$ and $s_j\to-\infty$. For any choice of
$x_j\in D(s_j,\vartheta_{s_j}\omega)$, every strong subsequential
limit of $\bigl(U(t,s_j;\omega)x_j\bigr)_{j\ge1}$ belongs to
$A(t,\omega)$.
\end{proposition}

\begin{proof}
Suppose that $x_\ast\in A(t,\omega)$. By \eqref{eq:omegalimit},
for each $j\ge1$ there exist an integer $n_j\ge j$ and a point
$x_j\in B(t-n_j,\omega)$ such that
\[
 \norm{U(t,t-n_j;\omega)x_j-x_\ast}_{\HH}<\frac1j.
\]
Thus $n_j\to\infty$ and $U(t,t-n_j;\omega)x_j\to x_\ast$ in $\HH$.
Conversely, if $U(t,t-n_j;\omega)x_j\to x_\ast$ in $\HH$ for
$n_j\to\infty$ and $x_j\in B(t-n_j,\omega)$, then for every $m\ge1$,
\[
 x_\ast\in
 \overline{\bigcup_{n\ge m}
 U(t,t-n;\omega)B(t-n,\omega)}^{\HH},
\]
since $n_j\ge m$ for all sufficiently large $j$. Taking the
intersection over $m$ yields $x_\ast\in A(t,\omega)$.

By \eqref{eq:radiusabs} and \eqref{eq:radiusabs-1}, we have for every
$\eta>0$,
\[
 e^{-\eta|s|}\sup_{x\in B(s,\omega)}\norm{x}_{\HH}^{2}
 \le c_0^{-1}e^{-\eta|s|}\mathscr R(s,\omega)
 \le c_0^{-1}c_{\eta/2}(\omega)e^{-\eta|s|/2}
 \longrightarrow 0
 \qquad (s\to-\infty).
\]
Choose $x_n\in B(t-n,\omega)$ for each $n\ge1$.
Applying Corollary~\ref{cor:compact} with $s_n=t-n\to-\infty$
and $N_n=\infty$, we obtain a strictly increasing sequence of
integers $(n_j)$ and a point $x_\ast\in\HH$ such that
\[
 U(t,t-n_j;\omega)x_{n_j}\longrightarrow x_\ast
 \qquad\text{in }\HH.
\]
Since $n_j\to\infty$ and $x_{n_j}\in B(t-n_j,\omega)$, the sequence
characterization of $A(t,\omega)$ gives $x_\ast\in A(t,\omega)$.
Thus $A(t,\omega)\ne\varnothing$.

To prove compactness, let $(y_j)$ be a sequence in $A(t,\omega)$.
For each $j\ge1$, choose an integer $n_j\ge j$ and a point
$x_j\in B(t-n_j,\omega)$ such that
\[
 \norm{y_j-U(t,t-n_j;\omega)x_j}_{\HH}<\frac1j.
\]
By Corollary~\ref{cor:compact}, there exist a subsequence
$(j_\ell)$ and a point $y_\ast\in\HH$ such that
\[
 U(t,t-n_{j_\ell};\omega)x_{j_\ell}\longrightarrow y_\ast
 \qquad\text{in }\HH.
\]
It follows that
\[
 \norm{y_{j_\ell}-y_\ast}_{\HH}
 \le \frac1{j_\ell}
 +\norm{U(t,t-n_{j_\ell};\omega)x_{j_\ell}-y_\ast}_{\HH}
 \longrightarrow0.
\]
Since $A(t,\omega)$ is closed by \eqref{eq:omegalimit},
we have $y_\ast\in A(t,\omega)$. Hence $A(t,\omega)$ is compact.

Finally, let $D\in\cD$, let $s_j\le t$ with $s_j\to-\infty$, and
choose $x_j\in D(s_j,\vartheta_{s_j}\omega)$. Let $x_\ast$ be any strong subsequential limit of
$\bigl(U(t,s_j;\omega)x_j\bigr)_{j\ge1}$ in $\HH$.
Relabeling the corresponding subsequence, we have
$U(t,s_j;\omega)x_j\rightarrow x_\ast$
in $\HH$.
By Lemma~\ref{lem:midpoint} with $N_j=\infty$, the integers
$k_j=\lfloor(t-s_j)/2\rfloor$ satisfy $k_j\to\infty$, and
$\widetilde x_j:=U(t-k_j,s_j;\omega)x_j
 \in B(t-k_j,\omega)$
for all sufficiently large $j$. In view of the process property, it holds that
\[
 U(t,t-k_j;\omega)\widetilde x_j
 = U(t,s_j;\omega)x_j
 \longrightarrow x_\ast
 \qquad\text{in }\HH.
\]
It follows from \eqref{eq:omegalimit} that $x_\ast\in A(t,\omega)$.

\end{proof}

\begin{theorem}\label{thm:main}
Suppose that Assumptions~\ref{ass:reaction}--\ref{ass:forcing} hold.
On the common invariant set $\Omega_0$, define
\[
 \cA(\tau,\omega):=A(\tau,\vartheta_{-\tau}\omega),
 \qquad (\tau,\omega)\in\R\times\Omega_0,
\]
where $A$ is given by \eqref{eq:omegalimit}.
Then $\cA$ is the unique compact random pullback attractor in $\cD$
for the cocycle $\varphi$ defined in \eqref{eq:cocycledefinition},  and is jointly measurable. It satisfies
\begin{align}
 &\varphi(t,\tau,\omega)\cA(\tau,\omega)
=\cA(\tau+t,\vartheta_t\omega),
 \qquad t\ge0,\label{eq:invariance}\\
 &\lim_{t\to\infty}\dist_{\HH}\bigl(
 \varphi(t,\tau-t,\vartheta_{-t}\omega)
 D(\tau-t,\vartheta_{-t}\omega),
 \cA(\tau,\omega)\bigr)=0
 \qquad\text{for every }D\in\cD.\label{eq:attraction}
\end{align}
For each $N\ge0$, the finite-lattice cocycle likewise has a unique
jointly measurable compact random pullback attractor $\cA_N$
in the corresponding class of tempered families in $\HH_N$.
For every $(\tau,\omega)\in\R\times\Omega_0$, the set
\[
 \cA(\tau,\omega)\ \cup\ \bigcup_{N\ge0}\iota_N\cA_N(\tau,\omega)
\]
is relatively compact in $\HH$ and is contained in the common
absorbing ball $\cB(\tau,\omega)$.
\end{theorem}

\begin{proof}
Fix $t\in\R$ and $\omega\in\Omega_0$. By \eqref{eq:radiusabs-1},
\eqref{eq:energytempered}, and Assumption~\ref{ass:forcing}, for
every $\varepsilon>0$ there exists $c_\varepsilon(\omega)>0$ such that
\[
 \sup_{x\in B(s,\omega)}\mathcal V(x)+F_{\lfloor s\rfloor}
 \le c_\varepsilon(\omega)e^{\varepsilon|s|},
 \qquad s\in\R.
\]
For $y\in A(t,\omega)$, thanks to Proposition~\ref{prop:attractorconstruction},
there exist positive integers $n_j\to\infty$ and points
$x_j\in B(t-n_j,\omega)$ such that
$U(t,t-n_j;\omega)x_j\rightarrow y$
in $\HH$.
Fix $0<\varepsilon<\lambda_0/4$. Applying \eqref{eq:realpatch} on
$[t-n_j,t]$ and using the lower bound in \eqref{eq:coercivity}, we have for all sufficiently large $j$,
\[
 c_0\norm{U(t,t-n_j;\omega)x_j}_{\HH}^{2}
 \le \frac12\mathscr R(t,\omega)
 +c_{\varepsilon,t}(\omega)e^{-(
 \lambda_0/2-2\varepsilon)n_j}.
\]
Letting $j\to\infty$ and taking the
supremum over $y\in A(t,\omega)$, we obtain
\begin{equation}\label{eq:attractorbound}
 \sup_{y\in A(t,\omega)}\norm{y}_{\HH}^{2}
 \le \frac{1}{2c_0}\mathscr R(t,\omega).
\end{equation}
Hence $A(t,\omega)\subseteq B(t,\omega)$ by \eqref{eq:radiusabs}.

Let $D\in\cD$. Suppose that there exist $s_j\to-\infty$,
$x_j\in D(s_j,\vartheta_{s_j}\omega)$, and $\varepsilon>0$ such that
\[
 \dist_{\HH}\bigl(\{U(t,s_j;\omega)x_j\},A(t,\omega)\bigr)
 \ge\varepsilon
 \qquad\text{for every }j.
\]
By Corollary~\ref{cor:compact} and
Proposition~\ref{prop:attractorconstruction}, a subsequence of
$U(t,s_j;\omega)x_j$ converges in $\HH$ to a point of $A(t,\omega)$,
a contradiction. Hence
\begin{equation}\label{eq:attractorbound-00}
 \lim_{s\to-\infty}
 \dist_{\HH}\bigl(U(t,s;\omega)D(s,\vartheta_s\omega),
                 A(t,\omega)\bigr)=0.
\end{equation}
This establishes pullback attraction to $A(t,\omega)$ under
the evolution process $U$ for every $D\in\cD$.

Fix $r\ge0$ and let $y\in A(t,\omega)$. Choose $n_j\to\infty$ and
$x_j\in B(t-n_j,\omega)$ such that $U(t,t-n_j;\omega)x_j\to y$.
By the process property and continuity in the initial state, we have
\[
 U(t+r,t-n_j;\omega)x_j
 =U(t+r,t;\omega)U(t,t-n_j;\omega)x_j
 \longrightarrow U(t+r,t;\omega)y
 \qquad\text{in }\HH.
\]
Since $B(s,\omega)=\cB(s,\vartheta_s\omega)$ and $\cB\in\cD$,
using Proposition~\ref{prop:attractorconstruction} yields that
$U(t+r,t;\omega)y\in A(t+r,\omega)$.

Conversely, let $y\in A(t+r,\omega)$. Choose
$s_j=t+r-n_j\to-\infty$ and $x_j\in B(s_j,\omega)$ such that
$U(t+r,s_j;\omega)x_j\to y$. According to  Corollary~\ref{cor:compact},
along a subsequence,
$U(t,s_j;\omega)x_j\rightarrow z$
in $\HH$.
Proposition~\ref{prop:attractorconstruction} gives $z\in A(t,\omega)$.
It follows from the process property and continuity in the initial
state that, along this subsequence,
\[
 y=\lim_{j\to\infty}U(t+r,s_j;\omega)x_j
  =U(t+r,t;\omega)z.
\]
Since $y\in A(t+r,\omega)$ was arbitrary and $z\in A(t,\omega)$,
we have $A(t+r,\omega)\subseteq U(t+r,t;\omega)A(t,\omega)$.
Together with the forward inclusion, this yields
\begin{equation}\label{eq:absoluteinvariance}
 U(t+r,t;\omega)A(t,\omega)=A(t+r,\omega).
\end{equation}
Thus, the family $\{A(t,\omega)\}_{t\in\mathbb R}$ is invariant
under the evolution process $U(\cdot,\cdot;\omega)$.

Let $A_m(t,\omega)$ be the closed tail union in
\eqref{eq:omegalimit}, and let $\{z_\ell\}_{\ell\ge1}$ be a
countable dense subset of the closed unit ball of $\HH$.
By the density of the scaled points
$\sqrt{c_0^{-1}\mathscr R(t-n,\omega)}\,z_\ell$ in $B(t-n,\omega)$
and the continuity of $U(t,t-n;\omega)$ in the initial state,
we obtain, for each $x\in\HH$,
\begin{equation}\label{eq:countabledistance}
 \dist_{\HH}(\{x\},A_m(t,\omega))
 =\inf_{\substack{n\ge m\\\ell\ge1}}
 \norm{x-U(t,t-n;\omega)
 \bigl(\sqrt{c_0^{-1}\mathscr R(t-n,\omega)}\,z_\ell\bigr)}_{\HH}.
\end{equation}
The right-hand side is jointly measurable in $(t,\omega)$.
Since $A_{m+1}(t,\omega)\subset A_m(t,\omega)$ and
$A(t,\omega)\subset A_m(t,\omega)$, the distances on the left
increase to a limit $d\le\dist_{\HH}(\{x\},A(t,\omega))$.
Choose $n_m\ge m$ and $x_m\in B(t-n_m,\omega)$ such that
\[
 \norm{x-U(t,t-n_m;\omega)x_m}_{\HH}
 \le \dist_{\HH}(\{x\},A_m(t,\omega))+\frac1m.
\]
By Corollary~\ref{cor:compact} and
Proposition~\ref{prop:attractorconstruction}, a subsequence of
these terminal states converges in $\HH$ to some $y\in A(t,\omega)$.
Thus $\dist_{\HH}(\{x\},A(t,\omega))\le\norm{x-y}_{\HH}\le d$, and
\begin{equation}\label{eq:measurabledistance}
 \dist_{\HH}(\{x\},A(t,\omega))
 =\lim_{m\to\infty}\dist_{\HH}(\{x\},A_m(t,\omega)).
\end{equation}
Together with \eqref{eq:countabledistance}, this proves that the
set-valued map $(t,\omega)\mapsto A(t,\omega)$ is jointly measurable.

Set $\omega_\tau=\vartheta_{-\tau}\omega$. Apply \eqref{eq:attractorbound-00} with terminal time $\tau$,
initial time $\tau-r$, and sample $\omega_\tau$. Since
$\vartheta_{\tau-r}\omega_\tau=\vartheta_{-r}\omega$ and
$A(\tau,\omega_\tau)=\cA(\tau,\omega)$, the pullback identity
\eqref{eq:pullbackidentity} yields \eqref{eq:attraction}. Moreover,
\[
 \varphi(r,\tau,\omega)\cA(\tau,\omega)
 =U(\tau+r,\tau;\omega_\tau)A(\tau,\omega_\tau)
 =A(\tau+r,\omega_\tau)
 =\cA(\tau+r,\vartheta_r\omega),
\]
which proves \eqref{eq:invariance}. The joint measurability of $A$
and of the base flow gives that of $\cA$. By
\eqref{eq:attractorbound}, $\cA\subset\cB$, so $\cA\in\cD$.

Let $\widetilde{\cA}\in\cD$ be a compact random pullback attractor
for $\varphi$. By invariance of $\widetilde{\cA}$ and
\eqref{eq:attraction}, we find that
\begin{align*}
 \dist_{\HH}\bigl(\widetilde{\cA}(\tau,\omega),\cA(\tau,\omega)\bigr)
 &=
 \lim_{r\to\infty}
 \dist_{\HH}\bigl(
 \varphi(r,\tau-r,\vartheta_{-r}\omega)
 \widetilde{\cA}(\tau-r,\vartheta_{-r}\omega),
 \cA(\tau,\omega)\bigr)=0.
\end{align*}
Interchanging the roles of $\cA$ and $\widetilde{\cA}$ gives
$\dist_{\HH}\bigl(\cA(\tau,\omega),\widetilde{\cA}(\tau,\omega)\bigr)=0$.
Since both sets are closed, $\widetilde{\cA}(\tau,\omega)=\cA(\tau,\omega)$
for every $(\tau,\omega)$.

For each finite $N$, the same argument in $\HH_N$, using
$U_N$ and $P_NB$, gives a unique jointly measurable compact
random pullback attractor $\cA_N$. In the process coordinates,
the corresponding family $A_N$ satisfies
$A_N(s,\omega)\subset P_NB(s,\omega)$ by the same radius estimate.

Finally, fix $(\tau,\omega)$ and let $(y_j)$ be any sequence in
$\cA(\tau,\omega)\cup\bigcup_{N\ge0}\iota_N\cA_N(\tau,\omega)$.
Use the conventions $\cA_\infty=\cA$, $A_\infty=A$,
$U_\infty=U$, and $P_\infty=\iota_\infty=\operatorname{Id}_{\HH}$.
For each $j$, choose $N_j\in\N_0\cup\{\infty\}$ such that
$y_j\in\iota_{N_j}\cA_{N_j}(\tau,\omega)$, and set $s_j=\tau-j$.
By invariance of $A_{N_j}$, we find that there exists
$x_j\in A_{N_j}(s_j,\omega_\tau)\subseteq P_{N_j}B(s_j,\omega_\tau)$
such that
\[
 y_j=\iota_{N_j}U_{N_j}(\tau,s_j;\omega_\tau)x_j.
\]
By \eqref{eq:radiusabs}, \eqref{eq:radiusabs-1}, and the
contractivity of $P_N$, the radii of the projected balls
$P_NB(s,\omega_\tau)$ grow subexponentially as $s\to-\infty$,
uniformly in $N$. Using Corollary~\ref{cor:compact}, we then obtain  a strongly convergent subsequence of $(y_j)$ in $\HH$.
This proves relative compactness of $
\mathcal A(\tau,\omega)\cup
\bigcup_{N\ge0}\iota_N\mathcal A_N(\tau,\omega)$. Furthermore,
for every $N\in\N_0\cup\{\infty\}$,
\[
\iota_N\mathcal A_N(\tau,\omega)
=\iota_N A_N(\tau,\omega_\tau)
\subseteq \iota_N P_N B(\tau,\omega_\tau)
\subseteq B(\tau,\omega_\tau)
=\mathcal B(\tau,\omega).
\]
\end{proof}

\section{Upper semicontinuity of attractors}\label{sec:approx}
In this section, we prove that the finite-lattice solutions
converge to those of \eqref{eq:model} on finite time intervals
and establish upper semicontinuity of the corresponding
pullback attractors.

\begin{lemma}\label{lem:residual}
Fix $s\in\R$, $T>0$, $\omega\in\Omega_0$, and $R>0$.
There exists a constant $c>0$ such that, for every $N\in\N_0$
and all $x\in\HH$ and $y_N\in\HH_N$ with
$\norm{x}_{\HH}\le R$ and $\norm{y_N}_{\HH_N}\le R$,
\begin{align}
 &\sup_{r\in[s,s+T]}
 \norm{ U^N(r,s;\omega)y_N-U(r,s;\omega)x}_{\HH}
 \notag\\
 &\qquad\le c\left(
 \norm{y_N-P_Nx}_{\HH_N}
 +\sup_{r\in[s,s+T]}\norm{Q_N U(r,s;\omega)x}_{\HH}
 \right),
 \label{eq:residualbound}
\end{align}
where the constant $c$ is independent of $N$ and may depend on
$s$, $T$, $\omega$ and $R$.
\end{lemma}

\begin{proof}
For the fixed sample $\omega$, let $(u,v)$ solve \eqref{eq:model}
with initial state $x$ at time $s$, and let $(u_N,v_N)$ solve its
$N$th finite-lattice truncation with zero boundary conditions and
initial state $y_N$ at time $s$. We regard $(u_N,v_N)$ as
$\HH$-valued by zero extension.

Let $h_*$ be the threshold in Lemma~\ref{lem:flow}, with $\theta$
chosen as in Proposition~\ref{prop:energy}. Since $w_\omega$ is
continuous and vanishes on the diagonal, we can choose a partition
common to the infinite-lattice system and all its finite truncations
such that
$s=t_0<\cdots<t_M=s+T$,
$w_\omega(t_j,t_{j+1})\le h_*^p$
for $0\le j<M$.
Combining \eqref{eq:smallflow}, \eqref{eq:driftlip-1}, and
\eqref{eq:coercivity} on each subinterval $[t_j,t_{j+1}]$ and
iterating the resulting bound over the common partition, we obtain
\begin{align}
 \sup_{r\in[s,s+T]}
 \left(\norm{(u(r),v(r))}_{\HH}
       +\norm{(u_N(r),v_N(r))}_{\HH}\right)\le c,
\label{eq:residualbound-1}
\end{align}
where $c$ is uniform in $N$ and over all initial data with norms
at most $R$.

Fix $0\le j<M$. On $[t_j,t_{j+1}]$, let $\phi$ be the
coordinatewise flow of Lemma~\ref{lem:flow} with
$\phi(t_j,\cdot)=\operatorname{Id}$, and let $\phi_N$ act by
the same scalar flows on the retained coordinates. For
$r\in[t_j,t_{j+1}]$, write
\[
 (u(r),v(r))=\bigl(\phi(r,z(r)),v(r)\bigr),
 \qquad
 (u_N(r),v_N(r))=\bigl(\phi_N(r,z_N(r)),v_N(r)\bigr).
\]
By \eqref{eq:smallflow}, we have
\begin{align}
 \max\bigl\{\norm{z(r)-u(r)}_2,\,
             \norm{z_N(r)-u_N(r)}_2\bigr\}
 \le \theta\norm{\mathbf a}_2.
\label{eq:residualbound-2}
\end{align}
This, together with \eqref{eq:residualbound-1} yields
\begin{align*}
 &\sup_{r\in[t_j,t_{j+1}]}
 \left(\norm{(z(r),v(r))}_{\HH}
       +\norm{(z_N(r),v_N(r))}_{\HH}\right)\\
 &\le
 \sup_{r\in[t_j,t_{j+1}]}
 \left(\norm{(u(r),v(r))}_{\HH}
       +\norm{(u_N(r),v_N(r))}_{\HH}\right)
 +2\theta\norm{\mathbf a}_2
 \le c+2\theta\norm{\mathbf a}_2.
\end{align*}
By contractivity of $P_N$, the states $(P_Nz,P_Nv)$ and
$(z_N,v_N)$ lie in a common ball with radius independent of $N$.

Since $\phi_N$ and $\phi$ use the same scalar flows $\phi_i$ for
$i\in\Lambda_N$ and $f$ acts coordinatewise with $f(0)=0$, we have
\[
 \phi_N(r,P_Nz)=P_N\phi(r,z)=P_Nu,
 \qquad
 f(P_Nu)=P_Nf(u).
\]
Applying $P_N$ to the infinite-lattice system in
\eqref{eq:transformed} and using
$P_N\Delta u=\Delta_NP_Nu+P_N\Delta Q_Nu$, we obtain, for almost
every $r\in[t_j,t_{j+1}]$,
\begin{align}
 P_N\dot z
 &=m(r,P_Nz)
   \bigl[\Delta_NP_Nu+f(P_Nu)-P_Nv+P_Ng(r)\bigr]
   +m(r,P_Nz(r))P_N\Delta Q_Nu(r),
\label{eq:residualbound-3}\\
 P_N\dot v
 &=\sigma P_Nu-\delta P_Nv+P_N\ell(r).
 \label{eq:residualbound-4}
 \end{align}
By the contractivity of $P_N$ and the bounds
$|m_i|\le 1+\theta\le 3/2$ and $\norm{\Delta}\le4$,
\begin{equation}\label{eq:boundaryresidual}
 \norm{m(r,P_Nz(r))P_N\Delta Q_Nu(r)}_2
 \le \frac32\norm{\Delta}\norm{Q_Nu(r)}_2
 \le 6\norm{Q_Nu(r)}_2.
\end{equation}
Since $(Q_Nu)_i=0$ for $i\in\Lambda_N$, it follows from the definition of $\Delta$
that
\[
 (P_N\Delta Q_Nu)_i
 =(Q_Nu)_{i+1}+(Q_Nu)_{i-1}
 =\mathbf{1}_{\{i=N\}}u_{N+1}
  +\mathbf{1}_{\{i=-N\}}u_{-N-1},
 \qquad i\in\Lambda_N.
\]
Thus the diffusion residual can be nonzero only at the boundary
sites $i=-N$ and $i=N$.

Subtracting the projected equations \eqref{eq:residualbound-3}
and \eqref{eq:residualbound-4} from the corresponding transformed
finite-lattice equations, we apply \eqref{eq:driftlip} to the
drift values at $(z_N,v_N)$ and $(P_Nz,P_Nv)$ and use
\eqref{eq:boundaryresidual} to estimate the diffusion residual.
The triangle inequality yields, for a.e. $r\in[t_j,t_{j+1}]$,
\[
 \norm{(\dot z_N-P_N\dot z,\dot v_N-P_N\dot v)}_{\HH}
 \le c\bigl(1+\norm{g(r)}_2\bigr)
       \norm{(z_N-P_Nz,v_N-P_Nv)}_{\HH}
       +6\norm{Q_Nu(r)}_2,
\]
where $c$ is independent of $N$.
Since $\phi_N(t_j,\cdot)=\operatorname{Id}$, we have
$z_N(t_j)=u_N(t_j)$ and $P_Nz(t_j)=P_Nu(t_j)$.
Applying Gronwall's inequality to the preceding differential
estimate and using the uniform Lipschitz bound for the coordinatewise
flow $\phi_N(r,\cdot)$ from Lemma~\ref{lem:flow}, we obtain
\begin{align*}
 &\sup_{r\in[t_j,t_{j+1}]}
 \norm{(u_N(r),v_N(r))-P_N(u(r),v(r))}_{\HH}\\
 &\le c\sup_{r\in[t_j,t_{j+1}]}
 \norm{(z_N(r),v_N(r))-P_N(z(r),v(r))}_{\HH}\\
 &\le ce^{
 c\int_{t_j}^{t_{j+1}}
 (1+\norm{g(\xi)}_2)\,\dd\xi}
 \left(
 \norm{(u_N(t_j),v_N(t_j))-P_N(u(t_j),v(t_j))}_{\HH}
 +6\int_{t_j}^{t_{j+1}}\norm{Q_Nu(\xi)}_2\,\dd\xi
 \right),
\end{align*}
where $c\ge1$ is independent of $j$, $N$, and the admissible
initial data.
Iterating this estimate over the partition, we conclude that
\begin{align*}
 &\sup_{r\in[s,s+T]}
 \norm{(u_N(r),v_N(r))-P_N(u(r),v(r))}_{\HH}\\
 &\le c^M
 \exp\!\left(c\int_s^{s+T}(1+\norm{g(\xi)}_2)\,\dd\xi\right)
 \Bigl(
 \norm{y_N-P_Nx}_{\HH}
 +6\int_s^{s+T}\norm{Q_Nu(\xi)}_2\,\dd\xi
 \Bigr).
\end{align*}
Consequently,
\begin{align*}
 &\sup_{r\in[s,s+T]}
 \norm{(u_N(r),v_N(r))-(u(r),v(r))}_{\HH}\\
 &\quad\le
 \sup_{r\in[s,s+T]}
 \norm{(u_N(r),v_N(r))-P_N(u(r),v(r))}_{\HH}
 +\sup_{r\in[s,s+T]}\norm{Q_NU(r,s;\omega)x}_{\HH}\\
&\quad\le c\Bigl(
 \norm{y_N-P_Nx}_{\HH_N}
 +\sup_{r\in[s,s+T]}\norm{Q_NU(r,s;\omega)x}_{\HH}
 \Bigr),
\end{align*}
where the last inequality uses
$\int_s^{s+T}\norm{Q_Nu(\xi)}_2\,\dd\xi
 \le T\sup_{r\in[s,s+T]}
 \norm{Q_NU(r,s;\omega)x}_{\HH}$
and $c$ is independent of $N$. This proves \eqref{eq:residualbound}.
\end{proof}

\begin{theorem}\label{thm:approx}
Under the assumptions of Theorem~\ref{thm:main}, for every $s\in\R$, $T>0$, $\omega\in\Omega_0$, and compact set $K\subset\HH$,
\begin{equation}\label{eq:finiteconsistency}
 \lim_{N\to\infty}\sup_{x\in K}\sup_{0\le t\le T}
 \norm{ U^N(s+t,s;\omega)P_Nx-U(s+t,s;\omega)x}_{\HH}=0.
\end{equation}
Moreover, the pullback attractors are upper semicontinuous under
zero-boundary spatial truncation. For every $\tau\in\R$ and
$\omega\in\Omega_0$,
\begin{equation}\label{eq:usc}
 \lim_{N\to\infty}\dist_{\HH}
 \bigl(\iota_N\cA_N(\tau,\omega),\cA(\tau,\omega)\bigr)=0.
\end{equation}
\end{theorem}

\begin{proof}
We first prove \eqref{eq:finiteconsistency}.
By Theorem~\ref{thm:cocycle}, for fixed $s$ and $\omega$ the solution
map $(t,x)\mapsto U(s+t,s;\omega)x$ for the infinite-lattice system
\eqref{eq:model} is continuous on $[0,T]\times K$. Hence
\[
 \mathscr K=\{U(s+t,s;\omega)x:0\le t\le T,\ x\in K\}
\]
is compact in $\HH$.
Given $\varepsilon>0$, choose a finite $\varepsilon$-net
$\mathscr K_\varepsilon\subset\mathscr K$. Since $\norm{Q_Nz}_{\HH}\le\norm{z}_{\HH}$ for all $z\in\HH$ and
$\norm{Q_Nz}_{\HH}\to0$ as $N\to\infty$ for each fixed $z\in\HH$,
we have
\[
 \limsup_{N\to\infty}\sup_{z\in\mathscr K}\norm{Q_Nz}_{\HH}
 \le \varepsilon+
 \limsup_{N\to\infty}
 \max_{y\in\mathscr K_\varepsilon}\norm{Q_Ny}_{\HH}
 =\varepsilon.
\]
As $\varepsilon>0$ is arbitrary, it follows that
\begin{equation}\label{eq:compacttails}
 \lim_{N\to\infty}\sup_{z\in\mathscr K}\norm{Q_Nz}_{\HH}=0.
\end{equation}
Choose $R>\sup_{x\in K}\norm{x}_{\HH}$. Thanks to
$\norm{P_Nx}_{\HH_N}\le\norm{x}_{\HH}<R$ for every $x\in K$,
Lemma~\ref{lem:residual} applies to the initial states $x$ and
$P_Nx$. Together with \eqref{eq:compacttails}, this yields
\begin{align*}
 \sup_{x\in K,0\le t\le T}
 \norm{U^N(s+t,s;\omega)P_Nx-
 U(s+t,s;\omega)x}_{\HH}
 \le c\sup_{z\in\mathscr K}\norm{Q_Nz}_{\HH}
 \rightarrow 0,~~~~N\to\infty,
\end{align*}
which proves \eqref{eq:finiteconsistency}.

We next prove \eqref{eq:usc}. Fix $\tau\in\R$ and $\omega\in\Omega_0$,
and set $\omega_\tau=\vartheta_{-\tau}\omega$. For each $T>0$,
applying Theorem~\ref{thm:main} at $(\tau-T,\vartheta_{-T}\omega)$
and using the identities
\[
 A_N(\tau-T,\omega_\tau)=\cA_N(\tau-T,\vartheta_{-T}\omega),
 \qquad
 B(\tau-T,\omega_\tau)=\cB(\tau-T,\vartheta_{-T}\omega),
\]
we conclude that
\[
 \overline{\bigcup_{N\ge0}
       \iota_N A_N(\tau-T,\omega_\tau)}^{\HH}
\]
is a compact subset of the closed ball $B(\tau-T,\omega_\tau)$
defined in \eqref{eq:radiusabs}.

Furthermore, by invariance of $A_N$ under the finite-lattice solution process,
for each $a_N\in\iota_N A_N(\tau,\omega_\tau)$ there exists
$b_N\in\iota_N A_N(\tau-T,\omega_\tau)\subset B(\tau-T,\omega_\tau)$
such that
$a_N=U^N(\tau,\tau-T;\omega_\tau)P_Nb_N$.
Using the triangle inequality and $b_N\in B(\tau-T,\omega_\tau)$,
we obtain
\begin{align}
 &\dist_{\HH}\bigl(\iota_N A_N(\tau,\omega_\tau),
                  A(\tau,\omega_\tau)\bigr)\notag\\
 &\quad\le
 \sup_{x\in\iota_N A_N(\tau-T,\omega_\tau)}
 \norm{U^N(\tau,\tau-T;\omega_\tau)P_Nx
      -U(\tau,\tau-T;\omega_\tau)x}_{\HH}\notag\\
 &\qquad+
 \dist_{\HH}\bigl(
 U(\tau,\tau-T;\omega_\tau)B(\tau-T,\omega_\tau),
 A(\tau,\omega_\tau)\bigr).
 \label{eq:uscsplitting}
\end{align}
For each fixed $T>0$, apply \eqref{eq:finiteconsistency} on the
compact closure of
$\bigcup_{N\ge0}\iota_N A_N(\tau-T,\omega_\tau)$, with initial
time $\tau-T$ and sample $\omega_\tau$. The first term on the
right-hand side of \eqref{eq:uscsplitting} therefore tends to
zero as $N\to\infty$. Taking the upper limit as $N\to\infty$
and using the pullback identity \eqref{eq:pullbackidentity}, we find that
\begin{align*}
 0
 &\le \limsup_{N\to\infty}
 \dist_{\HH}\bigl(\iota_N\cA_N(\tau,
 \omega),\cA(\tau,\omega)\bigr)
 \le \dist_{\HH}\bigl(
 \varphi(T,\tau-T,\vartheta_{-T}\omega)
 \cB(\tau-T,\vartheta_{-T}\omega),\cA(\tau,\omega)\bigr).
\end{align*}
Since $\cB\in\cD$, the right-hand side tends to zero as
$T\to\infty$ by \eqref{eq:attraction}. This proves \eqref{eq:usc}.
\end{proof}

\end{document}